\documentclass[11pt]{amsart}
\usepackage{amsmath,amssymb,amsthm,mathtools,mathrsfs}
\usepackage[a4paper,margin=28mm]{geometry}
\usepackage{xcolor}
\usepackage[hidelinks,bookmarksnumbered]{hyperref}
\hypersetup{
  pdftitle={Periods and multiplicities of simple affine weight modules},
  pdfauthor={Rongsheng Huang and Yongqi Luo},
  pdfsubject={Representations of affine Lie algebras},
  pdfkeywords={weight multiplicities, affine Lie algebra, loop module, twisted localization}
}
\newtheorem{theorem}{Theorem}[section]
\newtheorem{proposition}[theorem]{Proposition}
\newtheorem{lemma}[theorem]{Lemma}
\newtheorem{corollary}[theorem]{Corollary}
\theoremstyle{definition}

\newtheorem{example}[theorem]{Example}
\theoremstyle{remark}
\newtheorem{remark}[theorem]{Remark}
\numberwithin{equation}{section}
\DeclareMathOperator{\Supp}{Supp}
\DeclareMathOperator{\End}{End}
\DeclareMathOperator{\ad}{ad}
\newcommand{\G}{\mathcal G}
\newcommand{\HH}{\mathcal H}
\newcommand{\C}{\mathbb C}
\newcommand{\Z}{\mathbb Z}
\newcommand{\Q}{\mathbb Q}
\newcommand{\g}{\mathfrak g}
\newcommand{\hc}{\mathfrak h}
\newcommand{\Wfin}{\mathcal W_{\mathrm{fin}}}
\title[Periods and multiplicities of affine weight modules]{Periods and multiplicities of\\ simple affine weight modules}
\author{Rongsheng Huang}
\address[Rongsheng Huang]{School of Science, Jimei University, Xiamen, Fujian, 361021, P. R. China}
\email{hrs@jmu.edu.cn}
\author{Yongqi Luo}
\address[Yongqi Luo]{School of Science, Jimei University, Xiamen, Fujian, 361021, P. R. China}
\email{luoyongqi777@outlook.com}
\thanks{This work was supported by the National Natural Science Foundation of China
  (Grant No.~12401641).}
\date{}
\begin{document}
\begin{abstract}
Let $M$ be a simple weight module for a twisted or untwisted affine
Lie algebra, with finite-dimensional weight spaces for the full
Cartan subalgebra and nontrivial action of the derived algebra.
We prove that either $M$ has level zero and an invertible loop
endomorphism translates all weight spaces by a positive multiple
of the null root, or the multiplicities grow at least linearly
along some ray parallel to it.
At nonzero level the partition numbers give a lower bound. At level
zero the periodic case is characterized by reducibility on restriction
to the loop algebra. A least period then identifies the lattice of loop
submodules with the ideals of a Laurent polynomial ring. We recover
the period by reducing $M$ to a highest module for an imaginary
Borel. A single localization at commuting root vectors reverses
any complete reduction by degree-zero singular twists. We classify
the modules up to isomorphism with the degree derivation fixed.
\end{abstract}
\maketitle
\setcounter{tocdepth}{1}
\tableofcontents

\section{Introduction}\label{sec:intro}

Let $M$ be a simple affine weight module with finite-dimensional
weight spaces and nontrivial derived action. Fix all its Cartan
eigenvalues except that of the degree derivation $D$. As the latter varies
in steps of one, we obtain a row of weight multiplicities.
If each row is bounded, must the rows have a common period?
If one row is unbounded, must some row grow at least linearly?

Even constant rows can have arbitrarily large entries. Take the
simple highest weight module for $\mathfrak{sl}_2\otimes\C[u]/(u^2)$
whose highest vector $v$ satisfies
$(h\otimes1)v=0$ and $(h\otimes u)v=v$. Substitute $t=1+u$ and
form the loop module. It is simple, and the row at depth $k$ is
\[
 \ldots,\ k+1,\ k+1,\ k+1,\ k+1,\ \ldots .
\]
Indeed, there are $k+1$ monomials of degree $k$ in $f\otimes1$
and $f\otimes u$ (Remark~\ref{fcm:minimal-jets}).
Thus a bound for each row is a weaker hypothesis than a bound
for the entire array.

\subsection{The main results}
Write $\delta$ for the null root normalized by $\delta(D)=1$.
All weight spaces in the next theorem are for the full Cartan
subalgebra. We count a missing weight with multiplicity zero.
A \emph{period} of degree $r$ at level zero is an invertible
endomorphism $P$ of the underlying loop module satisfying $[D,P]=rP$.

\begin{theorem}\label{main:growth}
Let $M$ be a simple affine weight module with finite-dimensional weight
spaces and nontrivial action of the derived algebra. Exactly one of
the following holds.
\begin{enumerate}
\item The level is zero and $M$ admits a period $P$ of degree $r>0$.
In particular $P$ identifies $M_\lambda$ with $M_{\lambda+r\delta}$
for every $\lambda$.
\item There exist $\lambda\in\Supp M$, $\varepsilon\in\{1,-1\}$
and $c>0$ such that
\[
 \dim M_{\lambda+\varepsilon n\delta}\ge cn\qquad(n\in\Z_{\ge0}).
\]
At nonzero level one can replace $cn$ by the partition number
$p(n)$, with $p(0)=1$.
\end{enumerate}
At level zero the first alternative holds precisely when the
restriction to the loop algebra is reducible.
\end{theorem}

In particular, if $\dim M_{\lambda+n\delta}=o(|n|)$ as
$|n|\to\infty$ for every $\lambda$, a single operator translates
all the rows. Its least possible positive degree is intrinsic to $M$.
The hypothesis on the derived action excludes the one-dimensional
characters, which satisfy neither alternative.

Write $\mathfrak l$ for the loop algebra. Given a period $P$ of
least positive degree $r$, we prove in
Section~\ref{sec:finite-current-loops} that
\[
 \End_{\mathfrak l} M=\C[P,P^{-1}].
\]
The map $I\mapsto IM$ identifies the ideal lattice of this ring
with the full lattice of $\mathfrak l$-submodules of $M$.
Thus $E=M/(P-1)M$ is simple. Its weight spaces for the fixed
finite Cartan are sums over a single period.

To construct a period from the row bounds, we use successive singular
twists to reach a module with a highest space for a full imaginary Borel.
A translation of the highest space extends to the module. Each
localization preserves the group of period degrees
(Lemma~\ref{gen:period-localization}). The root vectors used in
the reduction need not commute. By comparing traces on translates
of a root lattice, we show that the same terminal module recovers
$M$ by a single localization at commuting root vectors
(Theorem~\ref{gen:simultaneous}).

Theorem~\ref{thm:full-classification} gives the classification.
A nonintegrable module in the second alternative is determined by
a standard parabolic and its simple inducing module. For the first
alternative we give finite local data for $E$. The allowable tensors
are determined by roots and their diagram orbits. Over each rotation
orbit of coefficient modules the remaining parameter, after a
reference component is chosen, lies in $\C/r\Z$.

\subsection{Relation to earlier work}
Futorny and Tsylke~\cite{FT} treated nonzero level, and Chari and
Chari--Pressley~\cite{Chari,CP} classified the integrable modules.
Dimitrov and Grantcharov~\cite{DG} addressed the classification at
all levels. Their Theorems~2.26 and~4.42 give the canonical parabolic
reduction and the cuspidal classification up to degree shift.
Their Theorem~3.35 gives a localization step at a pair of opposite
injective real roots. We use their analysis of root operators and
the notion of boundedness along a root from \cite[\S1.1]{DG}.

The distinction between bounded and unbounded rows already appears
in rank one. At level zero a mixed family of real roots gives a
linear lower bound along an arithmetic progression. In the mixed
case of Theorem~\ref{glob:parabolic-dichotomy} we obtain a bound
at every step of a ray (Corollary~\ref{growth:mixed}). In the
other nonintegrable case we deduce boundedness on each row and
recover a common period. For untwisted loops Eswara Rao~\cite{Rao}
obtained a loop realization under the hypothesis that the restriction
to the loop algebra is reducible. Here the period gives this
reducibility, for twisted as well as untwisted loops.

We relate the restriction to the graded module theory of Elduque
and Kochetov~\cite{EK}. For the coefficients we use Mathieu's
classification~\cite{M} and the bounded current algebra theorem of
Britten, Lau and Lemire~\cite{BLL}. The current algebra of a Levi
centre can retain higher jets. Proposition~\ref{cur:standard-graph-test}
specifies how they enter the test at an omitted simple root.
For untwisted loops, the uniform bound in
\cite[Proposition~4.41(ii)]{DG} requires the one allowed
infinite-dimensional factor to be bounded
(Example~\ref{ex:unbounded-factor}).

\subsection{Conventions}
We work over $\C$ until Corollary~\ref{full:arbitrary-field}.
Let $\g$ be a finite-dimensional simple Lie algebra with Cartan
subalgebra $\hc$ and pinned diagram automorphism $\sigma$ of order
$q$. Fix a primitive $q$th root of unity $\zeta$ and put
\[
 \g_{\bar n}=\{x:\sigma(x)=\zeta^{-n}x\},\quad
 \mathfrak l=L(\g,\sigma)=\bigoplus_{n\in\Z}\g_{\bar n}\otimes t^n,
 \quad \G=\mathfrak l\oplus\C K\oplus\C D .
\]
The last equality is a vector space decomposition. With a fixed nonzero
invariant form the brackets on $x_m=x\otimes t^m$ are
\[
 [x_m,y_n]=[x,y]_{m+n}+m\delta_{m,-n}(x,y)K,\qquad
 [D,x_m]=mx_m,\qquad [K,\G]=0 .
\]
We write $\mathcal A(\g)$ in the untwisted case. Put
$\hc_0=\hc^\sigma$, $\HH=\hc_0\oplus\C K\oplus\C D$.
The scalar by which $K$ acts on a simple weight module is its level.
At level zero we identify $\G/\C K$ with
$\widetilde{\mathfrak l}=\mathfrak l\rtimes\C D$.
An isomorphism of affine modules always intertwines $D$.
We write $V[b]$ for the shift replacing $D$ by $D+b$.

Let $\Delta$ be the affine root system, $Q=\Z\Delta$ its root lattice,
and $\Delta^{\rm re}$ the real roots. The root spaces are denoted by
$\G^\alpha$ or $\G_\alpha$. We use triples
$(e_\alpha,h_\alpha,f_\alpha)$ with
$[e_\alpha,f_\alpha]=h_\alpha$ and $[h_\alpha,e_\alpha]=2e_\alpha$.
We recall the following root data from \cite[Ch.~8]{Kac}.
The horizontal projections of real roots form the root system
$R_0$ of $\g^\sigma$, with additional doubles of short roots in
type $A_{2\ell}^{(2)}$. Every $\alpha\in R_0$ occurs at every
degree in $q\Z$. Each admissible degree recurs modulo $q$.
Some simple root orbit has length $q$, so Fourier sums of its
root vectors give a common horizontal root in every degree.
In particular real roots generate $Q$. On the real span of
the roots we use the usual positive semidefinite form with
radical $\mathbb R\delta$.

Write $\Wfin$ for the modules $V=\bigoplus_\lambda V_\lambda$
with $\dim V_\lambda<\infty$. A module is \emph{bounded} if these
dimensions are uniformly bounded, and \emph{$\delta$-bounded} if
\[
 c_V(\lambda)=\sup_{n\in\Z}\dim V_{\lambda+n\delta}<\infty
 \qquad(\lambda\in\HH^*).
\]
An integrable module has all real root operators locally nilpotent.
A cuspidal module is a simple member of $\Wfin$ on which they are
all injective. Throughout, simple modules are nonzero.

\section{Restriction to the loop algebra and simple loop components}
\label{sec:finite-current-loops}

What are the submodules of a simple affine module of level zero
when we forget the degree derivation $D$? For the untwisted loop
algebra of a simple Lie algebra, Eswara Rao proved that a reducible
restriction in the finite weight space category comes from a loop
module, and that such loop modules split into simple components
\cite[Theorems~2.15 and~4.1]{Rao}. We determine all submodules of
the restriction assuming only that one nonzero full weight space
is finite-dimensional. The proof uses graded density, which we
verify directly for $U(\mathfrak l)$ by shifting the action of $D$
on finitely many copies of the module. Compare the density statement
in \cite[Theorem~2.2(i)]{EK}.

Let $\mathfrak a$ be a complex reductive Lie algebra with Cartan
subalgebra $\mathfrak t$. Let $\sigma$ be an automorphism of order $q$ preserving
$\mathfrak t$ and a positive system. On the semisimple
part we take a diagram automorphism, allowing permutations of
isomorphic factors. With the eigenspace convention for twisted
loops, put
\[
 \mathfrak l=L(\mathfrak a,\sigma),\qquad
 \widetilde{\mathfrak l}=\mathfrak l\rtimes\C D,\qquad
 \mathfrak t_0=\mathfrak t^\sigma,\qquad
 \mathfrak c=L(\mathfrak t,\sigma).
\]
We write $x_n$ for an element of $\mathfrak l$ of degree $n$.
A full weight refers to $\mathfrak t_0\oplus\C D$, a horizontal
weight to $\mathfrak t_0$. We allow $\mathfrak a$ to be abelian
so that the results on restriction also apply to $\mathfrak c$.

\subsection{Submodules after restriction}

A \emph{period of degree $r$} on $V$ is an invertible
$\mathfrak l$-map $P$ of $V$ onto itself with $[D,P]=rP$.
We call a period of least positive degree a \emph{least period}.

\begin{theorem}[Restriction to the loop algebra]\label{fc:restriction}
Let $V$ be a simple $\widetilde{\mathfrak l}$-weight module
with at least one nonzero finite-dimensional full weight space.
Put $R=\End_{\mathfrak l}V$. If $V$ has no period of nonzero
degree, then $R=\C$ and $V$ is simple over $\mathfrak l$.
Otherwise, for any least period $P$, we have
$R=\C[P,P^{-1}]$ and a lattice isomorphism
\[
 \{\text{ideals of }R\}\xrightarrow[\ I\mapsto IV\ ]{\ \sim\ }
 \{\mathfrak l\text{-submodules of }V\}.
\]

In both cases $V\otimes_R-$ is exact and fully faithful.
For every $R$-module $X$ the map $Y\mapsto V\otimes_R Y$
identifies the submodules of $X$ with the $\mathfrak l$-submodules
of $V\otimes_R X$.
\end{theorem}

\begin{proof}
Put $U=U(\mathfrak l)$. If $v$ is a nonzero $D$-eigenvector,
then $Uv$ is stable under $D$ and hence equals $V$. In particular
we can write
\[
 V=\bigoplus_{m\in\Z}V_m,\qquad V_m=\ker(D-b-m)
\]
for some $b\in\C$. Each homogeneous part of an $\mathfrak l$-map
$V\to V$ is again an $\mathfrak l$-map. Only finitely many parts
can be nonzero, since their values on $v$ determine them.
A nonzero homogeneous map is invertible, since its kernel and
image are graded submodules. A map of degree zero preserves the
given finite-dimensional weight space. Subtracting one of its
eigenvalues gives a degree-zero map with nonzero kernel, hence
the zero map.

The degrees of the nonzero homogeneous maps thus form a subgroup
of $\Z$, with a one-dimensional space of maps in each such degree.
This proves the assertion about $R$. Regard $V$ as a right
$R$-module by $vP=Pv$ in the periodic case. If $P$ has degree $r$,
then
\[
 \left(\bigoplus_{m=0}^{r-1}V_m\right)\otimes_\C R
 \ \xrightarrow{\ \sim\ }\ V,\qquad v\otimes P^k\longmapsto P^kv.
\]
In either case $V$ has a homogeneous $R$-basis.

For distinct elements $v_1,\ldots,v_h$ of this basis we claim that
\[
 U(v_1,\ldots,v_h)=V^h.
\]
Add a scalar to $D$ on each copy of $V$ so that all $v_i$ have
the same eigenvalue. The left side is now a
$\widetilde{\mathfrak l}$-submodule of a direct sum of simple
modules. If it were proper, a nonzero map to one of the summands
would vanish on it. The restrictions of this map to the summands
belong to $R$ on forgetting $D$, giving a nontrivial $R$-linear
relation among the $v_i$.

Let $X$ be an $R$-module. If a loop submodule of $V\otimes_R X$
contains $\sum_i v_i\otimes x_i$, the claim shows that it contains
$v\otimes x_i$ for every $i$ and every $v\in V$. Thus it equals
$V\otimes_R Y$, where $Y\subseteq X$ consists of the $x$ for which
$V\otimes x$ lies in the submodule. Freeness recovers $Y$ uniquely
by taking coefficients in any one basis position. Taking $X=R$
gives the assertion about ideals.
Since $V$ is nonzero and free over $R$, tensoring is exact and
faithful and reflects isomorphisms. Apply the lattice assertion
to the graph of a map $V\otimes_R X\to V\otimes_R X'$.
The corresponding submodule of $X\oplus X'$ projects
isomorphically onto $X$, so it is the graph of an $R$-map.
This proves fullness.
\end{proof}

In the periodic case every nonzero loop submodule is $p(P)V$
for a unique polynomial $p$ with $p(0)=1$. The quotient has
length $\deg p$ and is the direct sum of its primary quotients
by the Chinese remainder theorem. For $a\ne0$ the submodules of
$V/(P-a)^kV$ form a chain with $k$ successive factors, all
isomorphic to $V/(P-a)V$. Distinct $a$ give nonisomorphic simple
modules by full faithfulness.

\subsection{The quotient by a least period}

For an $\mathfrak l$-module $(E,\rho)$ and $c\in\C^*$, let
$E^{[c]}$ have action $\rho^{[c]}(x_n)=c^n\rho(x_n)$. Its
rotation stabilizer is
\[
 \Gamma(E)=\{c\in\C^*\mid E^{[c]}\simeq E
                  \text{ as }\mathfrak l\text{-modules}\}.
\]
If $P$ is a least period of degree $r$ on $V$, its graded
centralizer $\C[P,P^{-1}]$ is the group algebra of $r\Z$.
The passage to $E=V/(P-1)V$ is the central specialization at
$P=1$ in \cite[Theorem~4.7 and Remark~4.15]{EK}. We recover $r$
as $|\Gamma(E)|$ and retain the $D$-eigenvalues of the lifts.

Given $b\in\C$, form the loop module
$\mathscr L(E;b)=E\otimes\C[z,z^{-1}]$ with action
\begin{equation}\label{fc:loop-action}
 x_n(v\otimes z^m)=\rho(x_n)v\otimes z^{m+n},\qquad
 D(v\otimes z^m)=(b+m)v\otimes z^m.
\end{equation}
Multiplication by $z$ is a period of degree one.
Fix a primitive $r$th root $\epsilon$ of unity. If an operator $u$
on $E$ satisfies
\begin{equation}\label{fc:u-normalization}
 u\rho(x_n)=\epsilon^n\rho(x_n)u,\qquad u^r=1,
\end{equation}
then $x_n$ takes the $\epsilon^i$-eigenspace $E^{(i)}$ of $u$
into $E^{(i+n)}$. Thus $\mathscr L(E;b)$ is the direct sum of
the submodules
\begin{equation}\label{fc:components-formula}
 W_j(E,u;b)=\bigoplus_{m\in\Z} E^{(m+j)}\otimes z^m,
 \qquad j\in\Z/r\Z.
\end{equation}

\begin{proposition}\label{fc:period-quotient}
Let $V$ be as in Theorem~\ref{fc:restriction}, with least period
$P$ of degree $r$. Write $V_m=\ker(D-b-m)$ as above and put
$E=V/(P-1)V$, with quotient map $\pi$. Then $E$ is simple and
\[
 E=\bigoplus_{m=0}^{r-1}\pi V_m,\qquad
 \pi V_{m+r}=\pi V_m,\qquad \Gamma(E)=\mu_r.
\]
Each restriction $\pi|_{V_m}$ is injective. The rule
$u\pi(v_m)=\epsilon^m\pi(v_m)$ for $v_m\in V_m$ gives a solution
of \eqref{fc:u-normalization}, unique up to a factor in $\mu_r$.
The map
\[
 v_m\longmapsto\pi(v_m)\otimes z^m
\]
identifies $(V,P)$ with $(W_0(E,u;b),z^r)$.
\end{proposition}

\begin{proof}
Simplicity and the assertions about $\pi$ follow by specializing
the free module of Theorem~\ref{fc:restriction} at $P=1$.
For $c\ne0$ we have an isomorphism of loop modules
\[
 V/(P-c^r)V\ \xrightarrow{\ \sim\ }\ E^{[c]},\qquad
 [v_m]\longmapsto c^m\pi(v_m).
\]
Indeed $Pv_m$ has degree $m+r$ and the map is an isomorphism
from $\bigoplus_{m=0}^{r-1}V_m$ onto $E$. By full faithfulness this
quotient is isomorphic to $E$ exactly when $c^r=1$, proving the
stabilizer assertion. The formula for $u$ now gives
\eqref{fc:u-normalization} directly. Any two solutions differ
by a scalar since $\End_{\mathfrak l}E=\C$, again by full
faithfulness. Their $r$th powers force this scalar to lie in
$\mu_r$. Finally $\pi V_m=E^{(m)}$, so the stated map is an
isomorphism in every degree and carries $P$ to $z^r$.
\end{proof}

For fixed $b,r,\epsilon$ this construction also identifies the
intertwiners. An affine map commuting with the chosen periods
induces a map of quotients commuting with $u$. Conversely such
a loop map of quotients lifts in every degree by
\eqref{fc:components-formula}. Evaluation at $z=1$ recovers the
original map of quotients.

A period $J$ of nonzero degree can be written $J=aP^k$ with
$a\ne0$ and $k>0$ after replacing $J$ by its inverse if necessary.
Since this replacement leaves $(J-1)V$ unchanged, we obtain
\[
 V/(J-1)V\simeq\bigoplus_{a\xi^k=1}E^{[c_\xi]},
 \qquad c_\xi^r=\xi,
\]
by factoring $aP^k-1$ and applying the Chinese remainder theorem.

\subsection{Finite current quotients}

Put $s=t^q$. Grouping the degrees modulo $q$ exhibits
$\mathfrak l$ as a free module of finite rank over
$\C[s,s^{-1}]$. For $f\in\C[s]$ of positive degree with
$f(0)\ne0$, put
\[
 I_f=f(s)\mathfrak l,\qquad B_f=\mathfrak l/I_f.
\]
We call $B_f$ a \emph{finite current quotient}. Repeated roots
of $f$ are allowed. Every proper cofinite ideal of $\C[t,t^{-1}]$
invariant under the $q$th roots of unity is generated by such an
$f(t^q)$, since the zeros of a generator occur in complete orbits
with constant multiplicity. For an arbitrary cofinite ideal the
product of the rotations of a generator gives an invariant multiple.

We need two facts about $L([\mathfrak a,\mathfrak a],\sigma)$.
Its horizontal weight-zero space consists of Cartan modes, since
averaging a point of the open positive chamber gives a regular
fixed point. Also this loop algebra is perfect. Indeed, in a sum of brackets expressing
an element of $\mathfrak a_{\bar n}\cap[\mathfrak a,\mathfrak a]$,
retain the pairs of eigenspaces with indices summing to $\bar n$
and lift each pair to degrees summing to $n$. As the Cartan modes
commute, the weight-zero space of this perfect algebra is spanned
by brackets of opposite nonzero horizontal weights.

\begin{proposition}\label{fc:cofinite-annihilator}
Suppose $\mathfrak a$ is semisimple. Every simple
$\mathfrak t_0$-weight $\mathfrak l$-module $E$ with
finite-dimensional weight spaces is annihilated by some $I_f$.
For nontrivial $E$ the monic polynomial of least degree with
this property can be computed at any one weight of $E$.
\end{proposition}

\begin{proof}
Fix $E_\lambda\ne0$. For each nonzero horizontal root $\alpha$
let $A_\alpha$ be the space of maps $E_\lambda\to E_{\lambda+\alpha}$
induced by $\mathfrak l_\alpha$, and let $B_\alpha$ be the space
of maps in the reverse direction induced by $\mathfrak l_{-\alpha}$.
Both are finite-dimensional.

Consider either space of maps $E_\nu\to E_{\nu+\beta}$ and
choose $h\in\mathfrak t_0$ with $\beta(h)=1$. Multiplication of
$x\in\mathfrak l_\beta$ by $s$ induces a well-defined operator
$S$ on this space. Indeed, if $X$ is the map induced by $x$, then
$[h\otimes s,x]=sx$ gives
\[
 S(X)=(h\otimes s)|_{E_{\nu+\beta}}X-X(h\otimes s)|_{E_\nu}.
\]
The same formula with $s^{-1}$ gives its inverse.

Let $f$ be the least common multiple of the minimal polynomials
of these shifts on all $A_\alpha$ and $B_\alpha$, taking $1$
for a zero space. Then $f(0)\ne0$. All nonzero horizontal
weight spaces of $I_f$ kill $E_\lambda$. So do the brackets
$[f(s)\mathfrak l_\alpha,\mathfrak l_{-\alpha}]$, since
$f(s)\mathfrak l_\alpha$ kills both $E_\lambda$ and
$E_{\lambda-\alpha}$ by the choices of $A_\alpha$ and $B_{-\alpha}$.
These brackets span the weight-zero space of $I_f$.
The common kernel of $I_f$ is a nonzero submodule, hence all of $E$.

Conversely, any polynomial $g$ with $g(s)\mathfrak l E=0$
satisfies $g(S)=0$ on each of these spaces. Hence $f$ divides
$g$, proving minimality. The case $f=1$ gives trivial action,
for which any admissible $I_g$ suffices.
\end{proof}

For untwisted simple $\mathfrak a$ the existence assertion is
\cite[Proposition~1.4]{Rao}. It requires neither integrability
nor a uniform bound on multiplicities. The assumption on the
centre matters here, since a central loop algebra may act by
a character satisfying no finite recurrence.

\subsection{Simple components}

Return to reductive $\mathfrak a$. Let $E$ be a nontrivial
simple $B_f$-module with finite-dimensional $\mathfrak t_0$-weight
spaces. Each full weight space of $\mathscr L(E;b)$ is then
finite-dimensional. To find a simple submodule we first find a
finite-dimensional space meeting every nonzero submodule.

\begin{lemma}\label{fc:cartan-period}
There are a weight $\lambda$ of $E$, an integer $M>0$, and
homogeneous elements $a_+,a_-\in U(\mathfrak c)$ of degrees
$M,-M$, respectively, acting invertibly on $E_\lambda$.
\end{lemma}

\begin{proof}
Choose a nonzero weight $\lambda$ if possible. Otherwise the
nonzero horizontal root spaces act trivially, so their brackets
show that the semisimple loops act trivially as well. Then
$E=E_0$ affords a nonzero character of the central loops,
and we take $\lambda=0$.

Triangularize the commuting Cartan modes on $E_\lambda$.
Each diagonal character is nonzero, by restriction to
$\mathfrak t_0$ in the first case and by the choice of $E$
in the second. The positive modes alone span the image of
$\mathfrak c$, and so do the negative modes, since $s$ is a
unit modulo $f$. For each character choose one mode of each
sign on which it is nonzero. Raise the chosen modes to powers
giving a common absolute degree $M$. For each sign a generic
linear combination of these powers has no zero diagonal entry.
\end{proof}

\begin{theorem}\label{fc:semisimple}
The module $\mathscr L(E;b)$ is a finite direct sum of simple
$\widetilde{\mathfrak l}$-modules.
\end{theorem}

\begin{proof}
Evaluation $\pi$ at $z=1$ is an $\mathfrak l$-map to $E$
which is injective in each degree. Every nonzero
$\widetilde{\mathfrak l}$-submodule is graded, so its image is
nonzero and hence equals $E$. In particular it contains a nonzero
homogeneous vector of horizontal weight $\lambda$. Applying $a_+$
or $a_-$ repeatedly brings such a vector into
\[
 H=\bigoplus_{m=0}^{M-1}E_\lambda\otimes z^m
\]
without killing it. Choose a nonzero submodule $N$ minimizing
$\dim(N\cap H)$. The submodule $V$ generated by $N\cap H$ is
simple, since every nonzero submodule of $V$ must contain $N\cap H$.

In $V$ repeated application of $a_+$ gives infinitely many
independent vectors mapping into $E_\lambda$. Thus $\pi|_V$ has
nonzero kernel. By Theorem~\ref{fc:restriction} this maximal
loop submodule is $(P-1)V$ after rescaling a least period $P$.
Write $r$ for its degree. Since $\pi P=\pi$, injectivity of
evaluation in each degree gives $P=z^r$ on $V$.
Proposition~\ref{fc:period-quotient} now gives $V=W_0(E,u;b)$,
and \eqref{fc:components-formula} gives the decomposition
\[
 \mathscr L(E;b)=\bigoplus_{j=0}^{r-1}z^{-j}V.
\]
Each translate is simple since multiplication by $z^{-j}$
merely shifts the $D$-eigenvalues.
\end{proof}

\begin{theorem}\label{fc:components}
The rotation stabilizer $\Gamma(E)$ is a finite cyclic group
$\mu_r$. For any primitive $r$th root $\epsilon$ there is a
solution $u$ of \eqref{fc:u-normalization}. For every such $u$
the $r$ submodules $W_j(E,u;b)$ in \eqref{fc:components-formula}
are precisely the simple components of $\mathscr L(E;b)$.
They are pairwise nonisomorphic with $D$ fixed, occur with
multiplicity one and have least period $z^r$.
\end{theorem}

\begin{proof}
The preceding proof and Proposition~\ref{fc:period-quotient}
give $\Gamma(E)=\mu_r$ and the decomposition for one choice of $u$.
Replacing $u$ by $\epsilon^a u$ replaces $W_j$ by $W_{j-a}$,
and this exhausts the choices. All translates have the same
period degrees. An affine isomorphism $z^{-i}V\to z^{-j}V$
would give, by precomposition with $z^{-i}$
and postcomposition with $z^j$, a period of degree $j-i$ on $V$. Thus $r\mid j-i$.
\end{proof}

On forgetting $D$ the same decomposition gives
$\mathscr L(E;b)\simeq V\otimes_R R^r$, where $V=W_0(E,u;b)$
and $R=\C[z^r,z^{-r}]$. Hence the loop submodules correspond
to the $R$-submodules of $R^r$ and the loop endomorphism algebra
is $M_r(R)$ by Theorem~\ref{fc:restriction}.

\begin{theorem}\label{fc:periodic-exhaustion}
Suppose $\mathfrak a$ is semisimple. Let $V$ be a simple
$\widetilde{\mathfrak l}$-weight module with finite-dimensional
full weight spaces and a period of nonzero degree. Then $V$ is
a component $W_j(E,u;b)$ for a nontrivial simple finite current
module $E$ with finite-dimensional horizontal weight spaces.
Theorem~\ref{fc:isomorphism} below gives the isomorphism criterion.
\end{theorem}

\begin{proof}
For a least period $P$, take $E=V/(P-1)V$ as in
Proposition~\ref{fc:period-quotient}. Its horizontal weight spaces
are sums of full weight spaces over one period and its finite
rotation stabilizer excludes trivial action. Apply
Proposition~\ref{fc:cofinite-annihilator} to $E$.
The identification of $V$ with $W_0(E,u;b)$ is the one given
by Proposition~\ref{fc:period-quotient}.
\end{proof}

\subsection{Isomorphisms with the derivation fixed}

For two stabilizers of the same order $r$ we use the same
primitive root $\epsilon$. If the second datum was written
with $\epsilon'=\epsilon^a$, replace its operator $u'$ by
$(u')^h$ with $ah\equiv1\pmod r$. This preserves the labelled
eigenspaces and hence the labels of the components.

\begin{theorem}\label{fc:isomorphism}
Take two sets of data $(E,u,j,b)$ and $(E',u',j',b')$ as in
Theorem~\ref{fc:components}. The corresponding components
$W_j(E,u;b)$ and $W_{j'}(E',u';b')$ are isomorphic over
$\widetilde{\mathfrak l}$ if and only if the following conditions
hold.
\begin{enumerate}
\item $d=b-b'\in\Z$.
\item $\Gamma(E)=\Gamma(E')=\mu_r$.
\item With the common primitive root convention, there are
$c\in\C^*$ and a linear isomorphism $T\colon E\to E'$ such that
for every homogeneous $x_n\in\mathfrak l$,
\begin{equation}\label{fc:isomorphism-data}
 \rho'(x_n)T=c^nT\rho(x_n),\qquad
 u'T=\epsilon^{d+j'-j}Tu.
\end{equation}
\end{enumerate}
For these data an isomorphism is given by
\[
 v\otimes z^m\longmapsto c^mTv\otimes (z')^{m+d}.
\]
\end{theorem}

\begin{proof}
An affine isomorphism $F$ must preserve the $D$-eigenvalues,
so it takes degree $m$ to degree $m+d$ and $d$ is an integer.
Conjugation by $F$ identifies the period groups, whose least
positive degrees are the stabilizer orders. Write $r$ for
their common value. By the proof of Theorem~\ref{fc:restriction}, loop maps of
degree $r$ on the second component form a one-dimensional space.
Thus $Fz^r=c^r(z')^rF$ for some $c\ne0$.

Write $F_m$ for the coefficient map of $F$ in degree $m$.
Then $F_{m+r}=c^rF_m$. Hence $T|_{E^{(m+j)}}=c^{-m}F_m$ is
well defined and maps this eigenspace onto $E'^{(m+d+j')}$.
This gives the second equation of \eqref{fc:isomorphism-data}.
The first follows from $F_{m+n}\rho(x_n)=\rho'(x_n)F_m$.
Conversely the second equation puts the displayed map in the
required component, and the first makes it commute with the
loop action. The choice of $d$ makes it commute with $D$.
\end{proof}

\begin{remark}[Current quotients and actual parameters]
Several polynomials $f$ may annihilate the same coefficient
module. The first equation of \eqref{fc:isomorphism-data}
compares $E^{[c]}$ and $E'$ as $\mathfrak l$-modules. In Chinese
remainder coordinates one scalar rotates all support points
and transports the local modules, including their jet actions.
Changing the representative of a point orbit transports its
module by the corresponding diagram automorphism.

For the trivial coefficient module $\C$ the stabilizer is
$\C^*$ and $\mathscr L(\C;b)$ is the infinite direct sum of the
one-dimensional modules with $D$-eigenvalues $b+m$, $m\in\Z$.
These modules occur separately in the classification.
\end{remark}

For example, take the untwisted loop algebra of
$\mathfrak{sl}_2$. Evaluate two copies of its two-dimensional
simple module $A$ at $a$ and $-a$, where $a\ne0$, and let $E$
be their tensor product. The stabilizer is $\{1,-1\}$, since
a rotation must preserve the pair of points and interchange of
the factors implements $-1$. Taking $u$ to be this interchange, we see that the two
components at $D$-eigenvalue $b$ are $S^2A$ and $\bigwedge^2 A$,
of dimensions three and one. At $b+1$ they are exchanged.
Thus the components are distinct for fixed $b$, and multiplication
by $z$ exchanges them with a unit shift of $D$.

\section{Weights on a line and the real roots}\label{bnd:section}

Two elementary calculations give the growth estimates we need.
At nonzero level we use the commuting number operators of a
Heisenberg algebra. At level zero a two-step calculation in a
rank-one loop algebra takes their place.

\subsection{The partition bound}
The following version of the level obstruction for bounded modules
\cite{BL} will also deal with an upper half-line.

\begin{proposition}\label{prop:bounded-level-zero}
Let $M$ be a weight module on which $K$ acts by a nonzero scalar.
Fix $\lambda\in\HH^*$ and put $T_a=M_{\lambda+a\delta}$ for $a\in\Z$.
If $0<\dim T_a<\infty$, then for one
sign, independent of $n$,
\[
 \dim T_{a\pm n}\ \ge\ p(n)\qquad(n\ge0).
\]
If $\dim T_a$ is bounded for $a\ge0$, then $T_a=0$ for all large
$a$. In particular a nonzero $\delta$-bounded module of scalar
level has level zero.
\end{proposition}

\begin{proof}
In the Cartan modes of degrees $j,-j$ choose $e_j,f_j$ scaled
so that $[e_i,f_j]=\delta_{ij}\operatorname{id}_M$ for $i,j>0$.
A simple coroot orbit of length $q$ supplies a nonzero Fourier
mode in every degree, and the invariant form pairs opposite
Cartan eigenspaces nondegenerately.
The operators $f_je_j$ commute. Choose a joint eigenvector in $T_a$
with eigenvalues $c_j$. In the $j$th mode use $f_j$ if
$c_j\in\Z_{\ge0}$ and $e_j$ otherwise. No monomial in the
chosen operators kills the vector. Applying the opposite powers
undoes the operation with respective factors
\[
 \prod_{i=1}^k(c_j+i),\qquad \prod_{i=0}^{k-1}(c_j-i).
\]
Distinct monomials give distinct joint eigenvalues. If both
directions were chosen, infinitely many of these monomials would
have degree zero. All choices therefore have the same sign,
and the monomials of absolute degree $n$ count the partitions
of $n$.

Under the half-line bound only downward choices occur at
nonnegative indices. Each eigenspace of $f_1e_1$ in a nonzero
$T_a$ with $a\ge0$ is stable under all the commuting number operators
and hence contains a joint eigenvector. Thus the $f_1e_1$-spectrum
there lies in $\Z_{\ge0}$ and $e_1f_1$ is invertible.
If $T_{a+n}\ne0$ for $a,n\ge0$ then
$\dim T_a\ge p(n)$, proving termination. In fact $f_1^n$ embeds
$T_{a+n}$ into $T_a$, increasing the $f_1e_1$-spectrum by $n$.
From a joint eigenvector with minimal $c_1$ the other $p(n)-1$
partitions supply independent vectors below this spectrum. Thus
$\dim T_a\ge\dim T_{a+n}+p(n)-1$ in this case, and
$\dim T_{a+2k}\le\max\{\dim T_a-k,0\}$ in all cases.
\end{proof}

\subsection{The two kinds of real roots}
\begin{lemma}[Root-operator dichotomy]\label{lem:root-dichotomy}
On a simple weight $\G$-module, each real-root operator is either
injective or locally nilpotent. The support of such a module is
contained in one coset of the root lattice $Q=\Z\Delta$.
\end{lemma}

\begin{proof}
For any ad-locally nilpotent $e$, the $e$-torsion is a
submodule by the Leibniz rule. So is each root-lattice
coset summand. Apply simplicity to both.
\end{proof}

For any nonzero weight module with this dichotomy, put
\[
 F=\Delta^f(M),\qquad I=\Delta^i(M),\qquad
 \Delta^{\mathrm{re}}=F\sqcup I,
\]
where $F$ and $I$ denote the locally nilpotent and injective roots.
We also call this property a \emph{shadow}. Restrictions to root
subalgebras and weight slices used below inherit the indicated
operator properties. Injectivity always refers to a nonzero module.

\begin{lemma}\label{lem:all-injective-finite-length}
Let $V$ be a nonzero weight module for a finite-dimensional simple
or an affine Lie algebra. Suppose its support is in one root-lattice
coset, its weight spaces are finite-dimensional, and every real-root
operator is injective. Then all those operators are bijective.
Every nonzero submodule and quotient has the same full support coset,
and $V$ has finite length at most $\dim V_\lambda$ for any support
weight $\lambda$.
\end{lemma}

\begin{proof}
For each submodule $W$, opposite root injections make
$\dim W_\mu$ constant on the coset, since real roots generate
the root lattice. Thus all real-root maps are bijective and any proper
inclusion of submodules strictly increases this single integer.
It follows that every nonzero subquotient has full support and
that the length is at most $\dim V_\lambda$.
\end{proof}

\begin{corollary}\label{lem:cuspidal-bound}
A cuspidal module fills one root-lattice coset with constant
positive multiplicity.
\end{corollary}
\begin{proof}
Apply Lemmas~\ref{lem:root-dichotomy} and~\ref{lem:all-injective-finite-length}.
\end{proof}

Boundedness alone would not give finite length here.
The direct sum of the characters $\C_n$ with zero derived action
and $D=n$, $n\in\Z$, has length infinity and multiplicities one
on its support. See \cite[Section~2.6]{DG} for the role of characters.

Assume for the moment that $0\ne M\in\Wfin$ has a shadow. We will
read the partition $F\sqcup I$ from the support alone.

\begin{lemma}\label{lem:one-sided-root-string}
The two kinds of real roots have the following support properties.
\begin{equation}\label{eq:shadow-support-properties}
 \begin{split}
 \alpha\in I&\ \Longrightarrow\
     \operatorname{Supp}M+\alpha\subseteq\operatorname{Supp}M,\\
 \alpha\in F&\ \Longrightarrow\
     \{n\geq0:\lambda+n\alpha\in\operatorname{Supp}M\}
     \text{ is finite for every }\lambda\in\operatorname{Supp}M.
 \end{split}
\end{equation}
The second assertion holds for any locally nilpotent real root
operator, regardless of the action in the opposite direction.
\end{lemma}

\begin{proof}
The first assertion follows by applying the injective operator.
If the second fails, local nilpotence gives highest vectors $w_k$
of weights $\lambda+k\alpha$ for arbitrarily large $k$. For large
$k$ the vector
\[
 e_\alpha^k f_\alpha^k w_k
 = k!\prod_{i=1}^k\bigl(\lambda(h_\alpha)+k+i\bigr)w_k
\]
is nonzero. This contradicts nilpotence with a common exponent on
the finite-dimensional space $M_\lambda$.
\end{proof}

Consequently
\begin{equation}\label{eq:injective-cone}
 \left(\sum_{\alpha\in I}\Q_{\ge0}\alpha\right)
          \cap\Delta^{\rm re}=I .
\end{equation}
Indeed, clearing denominators in an expression for a real root
in this cone gives an infinite arithmetic progression in its direction.

\begin{proposition}\label{prop:two-root-closure}
Both $F$ and $I$ are closed under positive rational combinations
which are real roots. More precisely, if
$\alpha,\beta\in F$ (respectively, $\alpha,\beta\in I$) and
$\gamma\in(\mathbb Q_{\geq0}\alpha+
\mathbb Q_{\geq0}\beta)\cap\Delta^{\mathrm{re}}$, then
$\gamma\in F$ (respectively, $\gamma\in I$).
\end{proposition}

\begin{proof}
The assertion for $I$ is \eqref{eq:injective-cone}. If
$\gamma=a\alpha+b\beta\in I$ with independent $\alpha,\beta\in F$ and
$a,b>0$, injectivity of $-\alpha$ would put
$b\beta=\gamma-a\alpha$ in the injective cone. By symmetry both
opposites are locally nilpotent. Hence both reflections preserve $I$, being implemented by
$\exp(e_\rho)\exp(-f_\rho)\exp(e_\rho)$.
As $(\gamma,\gamma)>0$, reflection in one generator decreases
its coefficient by a positive integer. Repeat until a coefficient
becomes nonpositive. The segment across this last step meets the
other positive ray, contradicting \eqref{eq:injective-cone}.
\end{proof}

\subsection{Root families}
Write $\bar\Delta$ for the images of real roots modulo $\mathbb R\delta$.
A \emph{family} consists of the roots with one such image. It is
\emph{pure} if all its members have the same type and \emph{mixed}
otherwise. Put $\delta'=q\delta$.

\begin{lemma}\label{lem:root-string-colours}
For each $\alpha\in R_0$, either the entire real-root string with
horizontal part $\alpha$ lies in $F$, the entire string lies in
$I$, or its two ends have different colours. In the last case the
same holds for $-\alpha$ with the same orientation. Both strings
are eventually in $F$ towards one end and in $I$ towards the
other. Along each mixed string the change of colour occurs only once.
In type $A_{2\ell}^{(2)}$, the extra string with horizontal part
$2\varepsilon_i$ has the same full or asymptotic type as the
string with horizontal part $\varepsilon_i$.
\end{lemma}

\begin{proof}
Each colour is an interval by Proposition~\ref{prop:two-root-closure}.
On the cofinal slice $\pm\alpha+n\delta'$, an index $p$ on the
first string sends each like-coloured opposite index $k$ to
$2p+k$ of that colour on the first, by adding twice the first
root to the second. Thus any upper or lower bound on one colour
of a mixed string transfers to the opposite string. Both colours
must occur there, since a full string of either colour would violate
the corresponding bound. Half of a doubled root lies between
successive short roots on this slice. Rational interpolation gives
the same constant colours and the same colours on the tails.
\end{proof}

Let $A,J,H\subset R_0$ denote the directions of families wholly
in $F$, wholly in $I$, and mixed, respectively. When the indicated
sum is a root, addition has the following effects.
\begin{align}
 A+A&\longrightarrow A,& J+J&\longrightarrow J,
      \label{eq:colour-addition-one}\\
 A+H&\longrightarrow A,& J+H&\longrightarrow J.
      \label{eq:colour-addition-two}
\end{align}
To see this, add the sets of indices of a given colour on the
$\delta'$-strings. A full set plus a nonempty one is full.
Rays pointing in the same direction add to a ray, whereas opposite
rays would fill $\Z$ in both colours. Thus mixed directions with
a root sum have the same orientation, shared by their sum.

\begin{lemma}\label{glob:full-family-bound}
One family contained in $I$ makes $M$ $\delta$-bounded.
\end{lemma}
\begin{proof}
Take $\beta+q\Z\delta$ in the family. For $n=kq+s$, $0\le s<q$,
the root $\beta-kq\delta$ embeds $M_{\lambda+n\delta}$ in
$M_{\lambda+\beta+s\delta}$. The $q$ target spaces are fixed.
\end{proof}

\subsection{An extreme weight}
We need an extreme weight both for a rank-one restriction and for
parabolic induction. The same finite cone suffices in either case.

\begin{lemma}\label{lem:finite-support-cone}
Let $Q$ be a lattice, let $B=\{\beta_1,\ldots,\beta_m\}\subset Q$, and put
\[
 S=\sum_{i=1}^m\mathbb Z_{\geq0}\beta_i,
 \qquad C=\sum_{i=1}^m\mathbb R_{\geq0}\beta_i.
\]
Let $X$ be a subset of an affine $Q$-coset. Suppose that
$X-\beta_i\subseteq X$ for every $i$, and that
\[
 \{n\in\mathbb Z_{\geq0}:x+n\beta_i\in X\}
\]
is finite for every $x\in X$ and every $i$.
Then $X\cap(\eta+C)$ is finite for every point $\eta$ of that affine
$Q$-coset. The point $\eta$ need not belong to $X$.
\end{lemma}

\begin{proof}
Taking integer parts of the coefficients places $C\cap Q$ in
$R+S$, where $R=Q\cap\sum_i[0,1]\beta_i$ is finite.
If $\eta+r+\sum_i n_i\beta_i\in X$ for $r\in R$ and $n_i\ge0$
integral, subtraction puts both $\eta+r$ and every
$\eta+r+n_i\beta_i$ in $X$. For fixed $r$ the ray hypothesis
therefore leaves only finitely many choices for each $n_i$.
\end{proof}

A functional $\varphi$ on the real root space gives sets
$\Delta^+,\Delta^0,\Delta^-$ according to its sign. We call
$\Delta^0\cup\Delta^+$ a principal parabolic set. It is
standard if $\varphi(\delta)\ne0$ and imaginary if
$\varphi(\delta)=0$. Write $\mathcal L$ for the algebra of the
zero roots together with $\HH$, and $\mathcal N^\pm$ for the sums
of the strictly positive and negative root spaces.

\begin{proposition}\label{prop:extreme-weight-corrected}
Let $M\ne0$ be a weight $\mathcal G$-module with finite-dimensional
weight spaces. Suppose that, for every
$\beta\in\Delta^+\cap\Delta^{\mathrm{re}}$, the root operator
$e_\beta$ is locally nilpotent and $f_\beta$ is injective.
Then there exists $\mu\in\operatorname{Supp}M$ such that
\[
 \mu+\gamma\notin\operatorname{Supp}M
 \qquad(\gamma\in\Delta^+).
\]
In particular, if $\mathcal N^+=\bigoplus_{\gamma\in\Delta^+}
\mathcal G^\gamma$, then $M^{\mathcal N^+}\ne0$.
\end{proposition}

\begin{proof}
We can assume there are strict positives. If $\varphi(\delta)\ne0$,
work in the affine system and take $\pi=1$. Otherwise work in $R_0$
and take $\pi$ to be horizontal projection. In either system choose a
base on which $\varphi$ is nonnegative, reversing the orientation of
$\delta$ if necessary. In the affine case this is the alcove
description of the affine Weyl group \cite[Ch.~6]{Kac}.
Write $I_0$ for the zero nodes and $J_0$ for the remaining nodes.
For $B=\{w\alpha_j:w\in W_{I_0},\,j\in J_0\}$ we have
\begin{equation}\label{eq:parabolic-root-cone}
 \pi(\Delta^+)\subset C=\sum_{\beta\in B}\mathbb R_{\ge0}\beta .
\end{equation}
In fact, given a linear form nonnegative on $B$, move it by the
finite Levi Weyl group into the Levi chamber. It is now nonnegative
on the whole base. The group preserves the strictly positive roots,
so separation gives the inclusion, also for doubled short roots.

Fix $\lambda\in\Supp M$. We apply Lemma~\ref{lem:finite-support-cone}
to $X=\pi((\Supp M-\lambda)\cap Q)$. Injectivity permits subtraction
of every member of $B$. For the identity projection the positive rays
are finite by Lemma~\ref{lem:one-sided-root-string}. For the
horizontal projection fix a lift $\mu\in\Supp M$ of a starting
point, relative to $\lambda$. If a lift
$\mu+k\beta+(uq+s)\delta$ occurs, subtract $\beta+uq\delta$ to
get $\mu+(k-1)\beta+s\delta$. For $0\le s<q$ these weights lie
on just $q$ lines parallel to $\beta$. On each nonempty line
apply the same lemma at any support weight. Thus $X\cap C$ is
finite. Lift a maximizer of $\varphi$ on this set. Adding a strict
positive would keep its projection in $C$ and increase its value.
\end{proof}

\subsection{The rank-one calculation at level zero}
\begin{lemma}
\label{bnd:positive-current}
Let $T$ be a $\delta$-bounded weight module for the level-zero algebra
$\mathfrak{sl}_2\otimes\mathbb C[t,t^{-1}]\oplus\mathbb CD$.
Put
\[
 T^+=\{v\in T:(\mathfrak{sl}_2\otimes t\mathbb C[t])v=0\}.
\]
Then every vector of $T^+$ is annihilated by the entire loop algebra.
No simplicity or shadow hypothesis is required.
\end{lemma}

\begin{proof}
Write $x_i=x\otimes t^i$. If a weight vector $v\in T^+$
has $h_0v\ne0$, interchange the two roots if needed so that
$e_0f_0v\ne0$. For $1\le k,l<n$,
\begin{equation}\label{bnd:triangular-matrix}
 h_k f_{n-k}\,e_{-l}h_{l-n}v=4e_{k-l}f_{l-k}v .
\end{equation}
Indeed $h_k$ kills the term $-h_{n-k-l}h_{l-n}v$ at level zero,
and the remaining commutation uses $f_lv=0$. The right side
vanishes for $k<l$ and equals $4e_0f_0v\ne0$ for $k=l$.
Applying these rows successively to any relation shows that the
$n-1$ vectors $e_{-l}h_{l-n}v$ are independent. They all have
weight $\operatorname{wt}v+\alpha-n\delta$, where $\alpha$ is
the root of $e$. This contradicts the line bound.

Thus $h_0$ kills the $\mathfrak{sl}_2$-stable space $T^+$, so the
constant algebra does too. Then $x_{-1}T^+\subseteq T^+$ by
commutation, whence $[\mathfrak{sl}_2\otimes1,\mathfrak{sl}_2
\otimes t^{-1}]$ kills it. Degrees $0,\pm1$ generate.
\end{proof}

\begin{lemma}\label{bnd:saturation}
Let $0\ne M\in\Wfin$ have a shadow and level zero.
If some real-root family is mixed, there exist $\mu\in\Supp M$
and $a\in\Z\setminus\{0\}$ such that
$\dim M_{\mu+na\delta}\ge n+1$ for every integer $n\ge0$.
In particular every family of a $\delta$-bounded module with
shadow at level zero is pure.
\end{lemma}
\begin{proof}
Lemma~\ref{lem:root-string-colours} gives opposite mixed directions
$\pm\beta$ with $\beta\in R_0$. Orient degrees towards the locally
nilpotent tails. Choose a sufficiently large positive multiple $d$
of $q$. On a nonzero weight slice for $\ker(\beta|_{\hc_0})$
restrict to the rank-one loop algebra in $t^d$ with derivation $D/d$.
The coroot and the fixed complementary coordinates determine the
horizontal weight, so its full weight spaces are finite. All positive
real modes are locally nilpotent, all negative ones injective.
Proposition~\ref{prop:extreme-weight-corrected} for the degree
functional supplies a nonzero positive-mode invariant. If all such
invariants were killed by $h_0$, the last paragraph of the preceding
proof would make all negative modes kill them too. Choose an
invariant weight vector $v$ with $h_0v\ne0$. Choose the sign
of the root $\alpha$ of $e$ as there. With $a=-d$ in this
orientation, \eqref{bnd:triangular-matrix} at $n+2$ gives $n+1$
independent vectors at $\mu+na\delta$, where
$\mu=\operatorname{wt}v+\alpha+2a\delta$.
\end{proof}

\begin{lemma}\label{glob:line-bound-consequences}
Let $M\ne0$ be a $\delta$-bounded weight module with shadow.
Then the central element acts as zero, and every real-root family
is entirely locally nilpotent or entirely injective.
\end{lemma}

\begin{proof}
Apply Proposition~\ref{prop:bounded-level-zero} on each central
eigenspace, then Lemma~\ref{bnd:saturation} on $M$.
\end{proof}

\section{The canonical parabolic}\label{sec:global-parabolic-bridge}
The parabolic can be read off from the two sets of real roots.
In particular, a root injective in both signs belongs to the Levi.
We use this to recover the parabolic reduction of
\cite[Theorem~2.26]{DG}.

\begin{proposition}\label{prop:compatible-parabolic}
Suppose a nonzero $M\in\Wfin$ has a shadow and both $F$ and $I$
are nonempty. There is a proper principal parabolic set $P_M$
whose real part is $F\cup(-I)$. Each Levi component has one type.
All real roots in the strict positive part lie in $F$ and their
opposites lie in $I$.
\end{proposition}

\begin{proof}
Suppose first that some family is pure. If none were injective,
$A$ and $H$ would be nonempty symmetric sets with no cross sum
a root, by \eqref{eq:colour-addition-one}--\eqref{eq:colour-addition-two}
and subtraction. They would be orthogonal, contradicting irreducibility.
Hence Lemmas~\ref{glob:full-family-bound} and~\ref{glob:line-bound-consequences}
make all families pure. In this case we use $R_0$ and the two types
at degree zero. If all families are mixed, opposite orientations
would again split $R_0$ orthogonally. In this case use the affine
root system, orienting $\delta$ towards $F$.

In either system put $P'=F\cup(-I)$ on real roots. It is closed
under positive rational pairs, since in the cross case
$a\alpha+b\beta\in I$ with $\alpha\in F$, $-\beta\in I$ would
force $\alpha\in I$ by subtraction. Choose a base minimizing the
finite number of positives outside $P'$. A simple reflection
would remove any offending simple root. Hence all positive real
roots belong to $P'$ by height descent, as any nonsimple one reflects
to a lower positive root $s_i\gamma$ with
$\gamma=s_i\gamma+\gamma(h_i)\alpha_i$ and $\gamma(h_i)>0$.

Nodes with both signs in $P'$ are integrable or doubly injective.
Their reflections preserve $I$ by integrability or
\eqref{eq:injective-cone}. For adjacent unlike nodes $i,j$,
with $i$ integrable, $s_i\alpha_j$ and $-\alpha_j$ in $I$
would force $\alpha_i\in I$ by the same cone identity.
Thus each component has one type. These nodes form a proper
Levi, since otherwise Weyl conjugacy would give just one type.
The remaining simple roots belong to $F\cap(-I)$, as do their Levi
translates. Let $\gamma=\sum c_i\gamma_i$ be a real root with
$c_i\in\Q_{>0}$ and $\gamma_i$ among these translates. Then $-\gamma\in I$
by \eqref{eq:injective-cone}. If $\gamma\in I$, the identity
$c_i\gamma_i=\gamma+\sum_{k\ne i}c_k(-\gamma_k)$ would put
$\gamma_i$ in $I$. Thus $\gamma\in F\cap(-I)$. Every root in
\eqref{eq:parabolic-root-cone} admits rational coefficients,
since the generators and the root have integral coordinates.
This identifies $P'$ with the real part of the standard parabolic
for these nodes.
In finite type extend its functional by zero on $\delta$ and use
Lemma~\ref{lem:root-string-colours}. The construction is intrinsic
(cf.~\cite[Proposition~2.10]{DFG}).
\end{proof}

\subsection{The inducing module}
Use $\mathcal P_M=\mathcal L_M\oplus\mathcal N_M^+$ for the
corresponding subalgebra. If all real roots have one type put
$\mathcal P_M=\G$. Write $V_{\mathcal P}(N)$ for the unique
simple quotient of the module induced from a simple Levi module
$N$ with trivial nilradical action.

\begin{theorem}\label{thm:parabolic-reduction-corrected}
Let $M$ be a simple weight $\mathcal G$-module with
finite-dimensional weight spaces. Then
\[
 N=M^{\mathcal N_M^+}
\]
is a simple weight $\mathcal L_M$-module and
$M\cong V_{\mathcal P_M}(N)$.
For two such modules, their isomorphism is equivalent to equality
of their canonically constructed parabolic subalgebras and
isomorphism of their corresponding Levi modules.
\end{theorem}

\begin{proof}
In the proper case Propositions~\ref{prop:compatible-parabolic}
and~\ref{prop:extreme-weight-corrected} give a primitive weight
vector $v$. For every such $v\ne0$, PBW gives
$M=U(\mathcal N_M^-)U(\mathcal L_M)v$. Hence all primitive
weights have the same maximal parabolic height. This entire layer
is primitive and generated over the Levi by any of its nonzero
weight vectors, so it is simple. In the induced module every
proper submodule misses this generating layer, hence so does
their sum by weights. This proves uniqueness of the head.
The partition recovers the parabolic and then its invariant top.
The extreme cases are immediate.
\end{proof}

\begin{theorem}\label{glob:parabolic-dichotomy}
Let $M\in\Wfin$ be simple and nonintegrable. Exactly one of the
following alternatives holds.
\begin{enumerate}
\item Every real-root family is mixed. The canonical
parabolic is standard, its Levi factor is finite-dimensional,
and $M$ is its simple parabolically induced quotient.
\item Every real-root family is pure. The module has level
zero and is $\delta$-bounded. If all real roots are injective,
it is cuspidal. Otherwise its canonical parabolic is a proper
imaginary parabolic.
\end{enumerate}
In the second alternative every irreducible affine component
of the canonical imaginary Levi has all its real roots locally
nilpotent or all its real roots injective. In particular, a
standard or mixed-string affine component cannot occur inside
that Levi.
\end{theorem}

\begin{proof}
If a full direction occurs, the proof of
Proposition~\ref{prop:compatible-parabolic} gives a full injective
one, also clear for cuspidal modules. Thus
Lemmas~\ref{glob:full-family-bound} and~\ref{glob:line-bound-consequences}
give purity and level zero. The same proposition identifies both
parabolics and their Levi types. Apply
Theorem~\ref{thm:parabolic-reduction-corrected}.
\end{proof}

\begin{corollary}\label{growth:mixed}
Let $0\ne M\in\Wfin$ have a shadow and level zero.
If all real-root families are mixed, there exist $\lambda\in\Supp M$,
a sign $\varepsilon$ and an integer $d>0$ such that
\[
 \dim M_{\lambda+\varepsilon m\delta}\ge 1+\lfloor m/d\rfloor
 \qquad(m\in\Z_{\ge0}).
\]
\end{corollary}
\begin{proof}
Orient degrees as in Lemma~\ref{bnd:saturation}, with $a=-d$.
Choose a horizontal root $\beta$ present in every degree.
For some $N>0$ the roots $\beta-(N+s)\delta$, $0\le s<d$,
all act injectively. Put $\lambda=\mu+\beta-N\delta$.
Writing $m=nd+s$ with $0\le s<d$, the corresponding injection
\[
 M_{\mu-nd\delta}\longrightarrow M_{\lambda-m\delta}
\]
gives the assertion, including $\lambda\in\Supp M$ at $m=0$.
\end{proof}

\subsection{Finite weight spaces for standard induction}

\begin{proposition}\label{glob:standard-induction-finite}
Let $\mathcal P=\mathcal L\oplus\mathcal N^+$ be a standard
parabolic subalgebra, and let $Q_{\mathcal L}$ be the root
lattice of its finite-dimensional Levi factor. If
$S\in\mathcal W_{\mathrm{fin}}(\mathcal L)$ has support
in one $Q_{\mathcal L}$-coset, then
\[
 U(\mathcal G)\otimes_{U(\mathcal P)}S
       \in\mathcal W_{\mathrm{fin}}(\mathcal G),
\]
where $\mathcal N^+$ acts trivially on $S$.
In particular this holds for every simple finite-weight
$\mathcal L$-module, and hence for its simple induced
quotient. Conversely, if the simple induced quotient has
finite weight spaces, so does its inducing module.
\end{proposition}

\begin{proof}
Give omitted nodes degree one and Levi nodes degree zero.
As $\deg\delta\ne0$, each degree of $\mathcal N^-$ has only
finitely many roots, at most one per horizontal projection.
Thus $U(\mathcal N^-)$ has finite-dimensional pieces by PBW.
Only degree $\deg(\mu-\nu)$ contributes to weight $\mu$ for any
$\nu\in\Supp S$, and each monomial pairs with one finite weight
space of $S$. Simple $S$ lies in one coset by simplicity and embeds
in the head, giving the converse.
\end{proof}

\begin{remark}
For a Borel with Levi $\HH$, inducing
$\bigoplus_{n\ge0}\C_{\lambda+n\alpha_i}$ gives infinitely many
independent vectors $f_i^n\otimes v_n$ at $\lambda$. Thus the support
condition matters for nonsimple data. Also every parabolic can
induce a character $\C_b$ as its simple head by starting with
the restriction of that character. This explains why we specify
the canonical parabolic.
\end{remark}

\begin{example}\label{example:shadow}
Let $S$ be a simple cuspidal $\mathfrak{sl}_2$-module with
one-dimensional weight spaces. Extend $S$ to
$\mathfrak p=\mathfrak{sl}_2[t]\oplus\mathbb CK\oplus\mathbb CD$
by letting $t\mathfrak{sl}_2[t]$, $K$, and $D$ act by zero.
For $V=U(\G)\otimes_{U(\mathfrak p)}S$, PBW gives
\[
 V=U(\mathfrak{sl}_2\otimes t^{-1}\mathbb C[t^{-1}])\otimes S .
\]
Each homogeneous piece of the first factor is finite-dimensional,
so $V\in\Wfin$. A positive-degree root operator is locally
nilpotent since the degrees of $V$ are bounded above by zero.
Every negative-degree real-root vector acts by left multiplication
on the first factor and is injective by PBW. For $x=e_0$ or $f_0$,
the action is $\ad x\otimes1+1\otimes x$. The first summand is
locally nilpotent, the second injective, and they commute. If their
sum kills $w$, then $(1\otimes x)^Nw=(-\ad x\otimes1)^Nw=0$
for sufficiently large $N$, whence $w=0$. Thus the shadow of $V$ is
\[
 F=\{\alpha+n\delta,-\alpha+n\delta:n>0\},\qquad
 I=\Delta^{\mathrm{re}}\setminus F .
\]
In particular $F\cup(-F)$ omits both horizontal roots.
Thus $F$ alone cannot be the real part of a parabolic set, as
would be required by the alternatives in \cite[Corollary~2.21]{DG}.
Proposition~\ref{prop:compatible-parabolic} uses $F\cup(-I)$.
\end{example}

\subsection{Integrable Levi factors}
We give a direct proof of the finite horizontal support consequence
of Chari--Greenstein~\cite{CG} needed on the untwisted slices below.

\begin{lemma}
\label{bnd:integrable-levi}
Let $\mathcal L$ be an imaginary Levi subalgebra of an affine Lie
algebra, and let $S\ne0$ be a level-zero weight $\mathcal L$-module
with finite-dimensional full Cartan weight spaces. Suppose that its
support lies in one root-lattice coset and all real-root operators of
$\mathcal L$ are locally nilpotent. Choose positive finite root
directions in each component of $\mathcal L$. Then $S$ contains a
nonzero vector annihilated by all real-root spaces with those positive
finite directions, in every admissible degree.
\end{lemma}

\begin{proof}
Fix the complementary Cartan coordinates and a degree residue
modulo $q$ for the degree-zero semisimple Levi $\mathfrak s$.
Every degree layer here is finite-dimensional. Indeed it is
generated over $\mathfrak s$ by the weight spaces with
$|\mu(h_\alpha)|\le1$ for every root of $\mathfrak s$. To see
this, if $\mu(h_\alpha)\ge2$, integrability gives
$S_\mu=e_\alpha S_{\mu-\alpha}$ and $\mu-\alpha$ has smaller
squared norm on the semisimple Cartan. We may use either sign
of $\alpha$. The integral weights of bounded norm form a finite
set, so descent terminates. Each of the generating weight spaces
is finite-dimensional and each vector generates a finite-dimensional
$\mathfrak s$-module by PBW and local nilpotence.

Fix a reference degree $b$ in the residue. Any nonzero
$\mathfrak s$-weight $\lambda$ at $b+qn$ has positive pairing
with some signed simple coroot $h_\alpha$, so at level zero
$f_\alpha\otimes t^{-qn}$ embeds its space in the layer at $b$.
Taking all residues (Levi roots preserve the complementary
coordinates, even for doubles) gives
\begin{equation}\label{bnd:finite-horizontal}
 \text{the horizontal support of the slice is finite.}
\end{equation}
A weight maximizing a functional positive on the prescribed
directions supplies the required vector in every degree where
that weight occurs.
\end{proof}

\section{Twisted localization}\label{loc:section}

Suppose the two root operators for $\pm\alpha$ are injective on a
simple module $M\in\Wfin$. We shall recover $M$ from a simple module
on which one of these operators is locally nilpotent. We use twisted localization as in \cite{M}, with the convention below.
The key to iterating the step in \cite[Theorem~3.35]{DG} is to
preserve every direction already acting locally nilpotently.

\subsection{The twist and its sign}

Write $U=U(\G)$ and fix a real-root triple $(e,h,f)$, with
$e=e_\alpha$, $f=f_\alpha$ and $[e,f]=h$. Since $\ad f$ is locally
nilpotent on $U$, the powers of $f$ form an Ore set. Write
\[
 U_f=U[f^{-1}],\qquad D_fM=U_f\otimes_U M.
\]
The functor $D_f$ is exact. Its natural map $M\to D_fM$ has kernel
the vectors killed by some power of $f$. We regard this map as an
inclusion whenever $f$ is injective.

For $x\in\C$ put
\begin{equation}\label{loc:theta}
 \Theta_x^f(u)=\sum_{j\ge0}\binom{x}{j}(\ad f)^j(u)f^{-j}
 \qquad(u\in U_f).
\end{equation}
The sum is finite since $\ad f$ kills $f^{-1}$. At nonnegative
integers $n$ the formula gives conjugation by $f^n$. Polynomial
continuation gives multiplicativity and
$\Theta_x^f\Theta_y^f=\Theta_{x+y}^f$. In particular $\Theta_x^f$
is an automorphism with inverse $\Theta_{-x}^f$.

We write $\Phi_f^x T$ for a copy of a $U_f$-module $T$ with action
$u v^{[x]}=(\Theta_x^f(u)v)^{[x]}$, and put
$D_f^x M=\Phi_f^x(D_fM)$. For $H\in\HH$ we have
\begin{equation}\label{loc:support-shift}
 \Theta_x^f(H)=H+x\alpha(H),\qquad
 \Supp(\Phi_f^x T)=\Supp T+x\alpha
\end{equation}
when $T$ is a weight module. For $n\in\Z$ the map
$v^{[n]}\mapsto f^{-n}v$ identifies $\Phi_f^n T$ with $T$.
The two choices of denominator give
\begin{align}
 \Theta_x^f(e)&=e-xhf^{-1}-x(x-1)f^{-1},&
 \Theta_x^f(h)&=h+2x,\label{loc:sl2-f}\\
 \Theta_x^e(f)&=f+xhe^{-1}-x(x-1)e^{-1},&
 \Theta_x^e(h)&=h-2x.\label{loc:sl2-e}
\end{align}

\subsection{Localization and parabolic induction}

Let $\mathcal P=\mathcal L\oplus\mathcal N^+$ be parabolic, with
opposite nilradical $\mathcal N^-$. Let $S$ be a weight module for
$\mathcal L$ supported in one coset of its root lattice. Extend $S$
by zero on $\mathcal N^+$ and put
\[
 M_{\mathcal P}(S)=U\otimes_{U(\mathcal P)}S,\qquad
 V_{\mathcal P}(S)=M_{\mathcal P}(S)/Z_{\mathcal P}(S).
\]
Here $Z_{\mathcal P}(S)$ is the largest submodule disjoint from
$S$. Indeed, by parabolic separation the sum of the weight spaces
in the specified coset is precisely $S$. If $\operatorname{pr}_S$
denotes projection to this layer, then
\[
 Z_{\mathcal P}(S)=\{v\in M_{\mathcal P}(S):
                       \operatorname{pr}_S(Uv)=0\}.
\]
Thus every nonzero submodule of $V_{\mathcal P}(S)$ meets its top
$S$, whether or not $S$ is simple.

\begin{proposition}\label{loc:parabolic}
Suppose $\alpha$ is a real root of $\mathcal L$ and $f=f_\alpha$
acts injectively on $S$. The following hold for every $x\in\C$.
\begin{enumerate}
\item The action of $f$ is injective on both $M_{\mathcal P}(S)$
and $V_{\mathcal P}(S)$.
\item $D_f^xM_{\mathcal P}(S)\simeq M_{\mathcal P}(D_f^xS)$.
\item $D_f^xV_{\mathcal P}(S)\simeq V_{\mathcal P}(D_f^xS)$.
\end{enumerate}
\end{proposition}

\begin{proof}
Write $T=M_{\mathcal P}(S)$ and $V=V_{\mathcal P}(S)$. The
$f$-torsion in $V$ is a submodule disjoint from $S$, hence zero.
By PBW the inclusion $S\subseteq D_fS$ embeds $T$ in
$U(\mathcal N^-)\otimes D_fS$. Here $f$ acts by
$\ad f\otimes1+1\otimes f$. The two terms commute, the first
is locally nilpotent and the second invertible. Thus $f$ is
invertible on the larger module, proving (1). The localized
inclusion has the entire top $D_fS$ in its image, so
\begin{equation}\label{loc:ordinary-induction}
 D_fT\simeq M_{\mathcal P}(D_fS).
\end{equation}

Since $[f,\mathcal N^+]\subseteq\mathcal N^+$, the twisted top is
still killed by $\mathcal N^+$. The map it induces from
$M_{\mathcal P}(D_f^xS)$ to $D_f^xT$ is, in the PBW coordinates
of \eqref{loc:ordinary-induction},
\[
 a\otimes s\longmapsto
 \sum_{j\ge0}\binom{x}{j}(\ad f)^j(a)\otimes f^{-j}s.
\]
This is the binomial power $(1+\ad f\otimes f^{-1})^x$.
Replacing $x$ by $-x$ gives its inverse and proves (2).

By exactness $D_f^xV$ is a quotient of this induced module with
the same top. To prove (3) it suffices to show that every nonzero
vector $w^{[x]}$ generates a submodule meeting the top. Clear a
denominator of $w\in D_fV$ and use the defining property of $V$
to find $a\in U$ with $0\ne aw\in S$. Choose $n$ so that
$f^n\Theta_{-x}^f(a)\in U$. This element sends $w^{[x]}$ to
$(f^naw)^{[x]}$, a nonzero vector in the top.
\end{proof}

\subsection{A singular twist}

\begin{lemma}\label{loc:socle}
Let $T$ be a weight module simple over $U_f$. If some positive
power of $e$ kills a nonzero vector of $T$, then $T$ contains a
unique simple $\G$-submodule. On it $e$ acts locally nilpotently.
\end{lemma}

\begin{proof}
Choose a nonzero weight vector $w$ with $ew=0$ and $hw=\mu w$.
If $\mu\in\Z_{\ge0}$, replace $w$ by $f^{\mu+1}w$. Indeed,
\[
 ef^nw=n(\mu-n+1)f^{n-1}w
\]
and $f$ is invertible, so the new vector is a nonzero highest
vector of weight $-\mu-2$ for the triple. In either case we now
have $e^nf^nw\in\C^\times w$ for all $n\ge0$.

Every nonzero $U$-submodule $A$ localizes to $T$. Clearing a
denominator of $w$ gives $f^nw\in A$ for some $n$, whence
$Uw\subseteq A$. Thus $Uw$ is simple and unique. Local nilpotence
of $e$ on $Uw$ follows from $ew=0$ and local nilpotence of
$\ad e$ on $U$.
\end{proof}

\begin{theorem}\label{loc:reconstruction}
Let $M\in\Wfin$ be simple. If both $e_\alpha$ and $f_\alpha$
are injective on $M$, there exist $x\in\C$ and simple modules
$N,L\in\Wfin$ with
\begin{equation}\label{loc:reconstruct}
 M\simeq D_{f_\alpha}^xN\simeq D_{e_\alpha}^{-x}L .
\end{equation}
The operator $e_\alpha$ is locally nilpotent on $N$ and $f_\alpha$
is locally nilpotent on $L$. Moreover,
\[
 \Delta^f(M)\subseteq\Delta^f(N)\cap\Delta^f(L),
\]
and every uniform bound on the multiplicities of $M$ holds for
both $N$ and $L$.
\end{theorem}

\begin{proof}
The injections in opposite directions between adjacent finite
weight spaces make $e=e_\alpha$ and $f=f_\alpha$ bijective.
Choose an eigenvector $v$ of $fe$ in a nonzero weight space, say
$fev=cv$ and $hv=\ell v$. Take either root $x$ of
\begin{equation}\label{loc:quadratic}
 c+x(\ell+1)-x^2=0.
\end{equation}
The reason for this choice is the identity
\[
 f\Theta_{-x}^f(e)v=\Theta_x^e(f)(ev)
                  =\bigl(c+x(\ell+1)-x^2\bigr)v
\]
from \eqref{loc:sl2-f} and \eqref{loc:sl2-e}. Thus the copies of
$v$ and $ev$ in $\Phi_f^{-x}M$ and $\Phi_e^xM$ are killed respectively
by $e$ and $f$. Each twisted module is simple over its localized
algebra. Lemma~\ref{loc:socle}, with the two roots exchanged in the
second case, gives simple submodules $N$ and $L$. Localizing them
recovers the two twists. Untwisting gives \eqref{loc:reconstruct}.

Both ambient supports are $\Supp M-x\alpha$, with multiplicities
unchanged. For $\beta\in\Delta^f(M)$ all positive $\beta$-rays
in this translate are finite by \eqref{eq:shadow-support-properties}.
Thus the same rays are finite on $N$ and $L$, forcing local
nilpotence of $e_\beta$. The multiplicity assertion follows from
the two inclusions.
\end{proof}

\begin{remark}
With $D_\alpha^x=D_{f_\alpha}^x$, the second localization in
\eqref{loc:reconstruct} is $D_{-\alpha}^{-x}L$. Rescaling a root
vector leaves \eqref{loc:theta} unchanged, so the sign of the
second parameter is independent of the normalization of $f_{-\alpha}$.
\end{remark}

\subsection{Commuting denominators}

For a finite family of commuting real-root vectors $f_i$ we may
invert them in any order. Indeed $\ad f_i$ kills the other
denominators and their inverses, so it remains locally nilpotent
at each stage. The resulting algebra is the common localization
by the universal property. The twists extend to this algebra and
commute, as follows first for integer parameters by conjugation
and then for all parameters by polynomial continuation.

\begin{proposition}\label{loc:uniqueness}
If $M,N$ are simple $\G$-modules on which $f$ is injective, then
$D_fM\simeq D_fN$ implies $M\simeq N$.
\end{proposition}

\begin{proof}
In a module simple over a common localization, any two nonzero
$U$-submodules intersect. Indeed, a nonzero vector of one lies in
the localization of the other, so a monomial in the denominators
moves it into the other without killing it. Now $D_fM$ is simple
over $U_f$, since any nonzero localized submodule meets $M$.
The embedded copies of $M$ and $N$ therefore coincide.
\end{proof}

Call $x$ \emph{singular for $(M,\alpha)$} if both root operators
are injective on $M$ and $e_\alpha$ has nonzero kernel in
$\Phi_{f_\alpha}^{-x}M$. A \emph{step} at $(\alpha,x)$ replaces
$M$ by the unique simple submodule of this twist. For a simple
$M\in\Wfin$ the proof of Theorem~\ref{loc:reconstruction} applies
to every such $x$. In fact, taking a weight vector in the kernel
recovers \eqref{loc:quadratic}. An order of several steps is
\emph{admissible} if each parameter is singular at the stage where
it is used.

Two distinct, nonopposite real roots are \emph{strongly orthogonal}
if neither their sum nor their difference is a root. Their triples
then commute, by the root-space bracket and the Jacobi identity.

\begin{proposition}\label{loc:commuting-steps}
Let $M\in\Wfin$ be simple and let $\alpha_i$ be finitely many
real roots acting injectively in both signs on $M$. Fix parameters
$x_i$ and write $f_i=f_{\alpha_i}$.
\begin{enumerate}
\item If the $f_i$ commute, all admissible orders of these steps
give isomorphic simple modules.
\item If the root triples commute pairwise, we may choose each
$x_i$ singular for $(M,\alpha_i)$ independently. Every order
is then admissible.
\end{enumerate}
\end{proposition}

\begin{proof}
For an index set $S$ put
\[
 T_S=\Bigl(\prod_{i\in S}\Phi_{f_i}^{-x_i}\Bigr)M .
\]
The operators $f_i$ are bijective on $M$, so $T_S$ is simple over
the common localization for $S$. Along an admissible order the
successive embeddings place the last module inside $T_S$.
Indeed, the next denominator acts bijectively on both sides of
the preceding embedding, which therefore respects its inverse.
The intersection argument of Proposition~\ref{loc:uniqueness}
gives (1).

For (2), suppose that we have obtained $N_S\subseteq T_S$ and
wish to add $j\notin S$. Both $j$-operators are unchanged by the
twists in $S$, so remain injective, hence bijective, on $N_S$.
Likewise both signs of each root in $S$ act bijectively on the
one-step module $N_{\{j\}}$. Thus
\[
 \Phi_{f_j}^{-x_j}N_S,\qquad
 \Bigl(\prod_{i\in S}\Phi_{f_i}^{-x_i}\Bigr)N_{\{j\}}
\]
are nonzero $U$-submodules of $T_{S\cup\{j\}}$. Their intersection
is nonzero. On the second submodule $e_{\alpha_j}$ is locally
nilpotent, so it has a nonzero kernel on the intersection.
This makes $x_j$ singular for $(N_S,\alpha_j)$ and completes the
induction.
\end{proof}

\subsection{Compatibility with loop modules}

For $\mathcal A(\g)$ and $a_i\in\C^\times$ write
$\mathscr L_{\mathbf a}(W_0,\ldots,W_k;b)$ for
\eqref{fc:loop-action} on the tensor product of the $\g$-modules
$W_i$ evaluated at $a_i$. Thus $K=0$ and
\[
 \rho(u\otimes t^m)=\sum_{i=0}^k a_i^m u^{(i)},
\]
where the superscript denotes action on the indicated factor.

\begin{proposition}\label{loc:loop}
Suppose $f=f_\alpha\in\g$ is injective on $W_0$ and
$W_1,\ldots,W_k$ are finite-dimensional. For $r\in\Z$ put
$F_r=f\otimes t^r$, a negative root vector for $\alpha-r\delta$.
Then for every $x\in\C$,
\begin{equation}\label{loc:twisted-loop}
 D_{F_r}^x\mathscr L_{\mathbf a}(W_0,W_1,\ldots,W_k;b)
 \simeq
 \mathscr L_{\mathbf a}(D_f^xW_0,W_1,\ldots,W_k;b-rx).
\end{equation}
In particular ordinary localization commutes with the loop
construction.
\end{proposition}

\begin{proof}
Replace $W_0$ by $D_fW_0$. On the enlarged module $F_r$ shifts
the degree by $r$ and acts on coefficients by
\[
 A+B=A(1+Q),\qquad A=a_0^r f^{(0)},\quad
 B=\sum_{i=1}^k a_i^r f^{(i)},\quad Q=A^{-1}B.
\]
Here $A$ is invertible and commutes with $B$. Choose $m$ with
$B^{m+1}=0$. Then $F_r$ is invertible and $F_r^{n+m}$ clears
every denominator $f^n$ by the binomial formula. This identifies
the enlarged module with the ordinary localization.

The degree shift commutes with the loop operators. Thus for
integer $x$ the map $(1+Q)^{-x}$ intertwines their conjugation
by $F_r^x$ with conjugation by $A^x$, which twists only the
first factor. The intertwiner and its inverse are finite binomial
sums, so \eqref{loc:theta} extends the identities polynomially
to every $x$. Finally $\Theta_x^{F_r}(D)=D-rx$, and the
intertwiner preserves degrees.
\end{proof}

\section{Simultaneous localization}\label{sec:simultaneous-localization}

Let $M$ be a simple $\delta$-bounded module. We first reduce $M$
to a highest module for a full imaginary Borel by successive
singular twists. The chosen root vectors need not commute.
We shall show that the same highest module recovers $M$ by a
single localization at commuting root vectors. The two procedures
may use different sets of roots.

\subsection{Line bounds and the reduction}

\begin{lemma}\label{gen:line-bound-localization}
Suppose $M$ has finite-dimensional weight spaces and $\alpha$ is
a degree-zero real root acting injectively in both signs. Both
operators are bijective. If $M$ is $\delta$-bounded, then
\[
 c_M(\lambda+k\alpha)=c_M(\lambda)\qquad(k\in\Z).
\]
Every submodule $N\subseteq\Phi_{f_\alpha}^{-x}M$ is then
$\delta$-bounded, with
\begin{equation}\label{gen:line-bound-shift}
 c_N(\lambda)\le c_M(\lambda+x\alpha).
\end{equation}
\end{lemma}

\begin{proof}
Opposite injections between adjacent finite weight spaces are
bijections, giving the first equality. Apply
\eqref{loc:support-shift} to each weight $\lambda+n\delta$,
restrict to $N$, and take suprema.
\end{proof}

Let $R_0$ be the root system of $\g^\sigma$ at degree zero. Write
\[
 B(M)=\{\alpha\in R_0:\ \alpha,-\alpha\in\Delta^i(M)\}.
\]
A \emph{reduction} chooses any $\alpha\in B(M)$ and any singular
parameter for $(M,\alpha)$, takes the corresponding step, and
repeats until $B$ is empty. We count a set of steps as one
\emph{round} if the root triples commute pairwise and the
parameters are singular at the start of the round.

For a choice of positive horizontal roots let $\mathcal N_{\rm im}^+$
be the sum of the real-root spaces with those directions in all
admissible degrees. Put
\[
 \mathcal H_{\rm im}=\HH\oplus\bigoplus_{n\ne0}\G_{n\delta},
 \qquad
 \mathcal P_{\rm im}=\mathcal H_{\rm im}\oplus\mathcal N_{\rm im}^+ .
\]
In particular $\mathcal H_{\rm im}$ contains $D$.

\begin{theorem}[Finite reduction]\label{bnd:finite-reduction}\label{gen:finite-reduction}
Let $M\in\Wfin$ be simple and $\delta$-bounded. Every reduction
terminates. It gives simple $\delta$-bounded modules $M_0=M,
M_1,\ldots,M_s$ with
\begin{equation}\label{gen:chain}
 M_{j-1}\simeq D_{f_{\alpha_j}}^{x_j}M_j\qquad (1\le j\le s),
 \qquad M_s\simeq V_{\mathcal P_{\rm im}}(R)
\end{equation}
for some choice of positive horizontal roots and a simple weight
$\mathcal H_{\rm im}$-module $R$. Each $f_{\alpha_j}$ is injective
on $M_j$. Any uniform multiplicity bound for $M$ holds throughout.

If the components of $B(M)$ have ranks $n_i$, then
\[
 \sum_i\lceil n_i/2\rceil\ \le\ s\ \le\ \sum_i n_i
 \ \le\ \operatorname{rank}\g^\sigma\ \le\ |\bar\Delta|.
\]
When $B(M)\ne\varnothing$ some reduction takes at most
$\max_i\lceil\log_2(n_i+1)\rceil$ rounds.
\end{theorem}

\begin{proof}
Proposition~\ref{prop:bounded-level-zero} gives level zero, since
$K$ acts by a scalar on a simple weight module. By
Lemmas~\ref{bnd:saturation} and~\ref{lem:root-string-colours}
the root types at degree zero determine the types in all degrees,
including the doubled directions. By symmetry and
\eqref{eq:injective-cone} we have
\begin{equation}\label{loc:saturated-B}
 B(M)=R_0\cap\operatorname{span}_{\Q}B(M).
\end{equation}
In particular $B(M)$ is a root subsystem.

Take a step at $\alpha\in B(M)$. By
Theorem~\ref{loc:reconstruction} and
Lemma~\ref{gen:line-bound-localization} the new module has the
required bounds and its subsystem is contained in
$B(M)\setminus\{\pm\alpha\}$. If the rank were unchanged, its
rational span would still contain $\alpha$, contrary to
\eqref{loc:saturated-B} for the new module. Thus the reduction
terminates and $s\le\sum_i n_i$.

For the reverse bound choose a base of the current subsystem
with $\alpha$ an end node in its component, allowing a singleton.
Indeed, the Weyl group is transitive on roots of a given length,
and in each of the types $B,C,F_4,G_2$ the two ends have different
lengths. A simple root other than $\alpha$ and its possible
neighbour has both operators commuting with $f_\alpha$. To see
this, neither its sum nor its difference with $\alpha$ is a root
of the subsystem, hence neither is in $R_0$ by
\eqref{loc:saturated-B}. Both operators therefore remain injective
through twisting and restriction. A step decreases the rank in
just one initial component, by at most two. This proves the lower
bound.

For the bound on rounds, bipartition the Dynkin tree of each
current component and take a larger colour class in each tree.
The selected triples commute by the same root argument.
Proposition~\ref{loc:commuting-steps} allows us to perform all
these steps in any order. Every step lowers the rank in its own
initial component, and at least half the current nodes there
are chosen. A component of rank $n_i$ therefore contributes
at most $\lfloor n_i/2^k\rfloor$ to the rank after $k$ rounds.

At termination no real root acts injectively in both signs. If
the terminal module is integrable, take the entire algebra as
Levi. Otherwise Proposition~\ref{prop:compatible-parabolic} gives
an imaginary parabolic whose Levi roots are integrable, since the
two signs on each Levi root have the same type.
Theorem~\ref{thm:parabolic-reduction-corrected} gives a simple
primitive top. Lemma~\ref{bnd:integrable-levi} supplies a vector
there killed by all positive real Levi currents. Extending the
Levi positive system by the nilradical gives a full imaginary
Borel. Its primitive space $R$ is simple over $\mathcal H_{\rm im}$
by the same top-layer argument, giving the last isomorphism of
\eqref{gen:chain}.
\end{proof}

\subsection{The number of steps in type $A$}

The minimum number of steps and the minimum number of rounds
can be computed separately even when different choices give
different terminal modules. Consider $\g=\mathfrak{sl}_n$,
$n\ge2$, and put
\[
 Q_{\rm fin}=\{p\in\Z^n:\ \textstyle\sum_i p_i=0\}.
\]
Choose $a\in\C^n$ with every $a_i\notin\Z$. Take the one-point
loop at $1$ on the module with basis $v_p$, $p\in a+Q_{\rm fin}$,
and action
\[
 E_{ij}v_p=p_jv_{p+\varepsilon_i-\varepsilon_j}.
\]
These are the operators $x_i\partial_j$ on formal monomials.
The full weight spaces of the loop module are lines connected
by real-root operators, so the module is simple.

Extend the horizontal action to $\mathfrak{gl}_n$ by letting
$\sum_iH_i$, $H_i=E_{ii}$, act by $\sum_i a_i$. Throughout the
reduction we have
\[
 E_{ij}E_{ji}=H_i(H_j+1)\qquad(i\ne j).
\]
Indeed the horizontal annihilator is stable under $\ad f$ for
each degree-zero denominator $f$. Thus \eqref{loc:theta} preserves
these identities when we twist and pass to a submodule.

At any stage the current weights $p_i$ of the $H_i$ have fixed
residues modulo $\Z$. The root $\varepsilon_i-\varepsilon_j$
belongs to $B$ precisely when both residues are nonzero. In that
case the two products above are invertible. Conversely, if both
root operators are bijective and one coordinate is integral, we
can move it to zero, contradicting one of the identities.
For this root \eqref{loc:quadratic} becomes
\[
 (p_j+x)(p_i+1-x)=0.
\]
Either choice replaces the two residues by their sum and zero,
in one order or the other.

Let $\mathcal P$ range over partitions of $\{1,\ldots,n\}$ for
which $\sum_{i\in C}a_i$ is integral for all but at most one block
$C$. The minimum number of steps and the minimum number of
rounds are respectively
\[
 n-\max_{\mathcal P}|\mathcal P|,
 \qquad
 \min_{\mathcal P}\left\lceil\log_2\max_{C\in\mathcal P}|C|\right\rceil .
\]
To see this, draw an edge for each chosen pair. Each connected
component retains at most one nonzero residue, equal to its
original sum modulo $\Z$. Each step therefore joins two components.
The commuting triples of a round correspond to disjoint pairs,
so after $d$ rounds each component has at most $2^d$ vertices.
The terminal components give an allowed partition. Conversely,
within each block pair off as many nonzero residues as possible
in each round. This takes at most $|C|-1$ steps per block and
at most $\lceil\log_2|C|\rceil$ rounds there. The final residue
in a block with integral sum must vanish. This proves both formulas.
Taking all $a_i=1/2$ attains the lower step bound in
Theorem~\ref{gen:finite-reduction}. Taking all $a_i=1/(n+1)$
attains both upper bounds.

Commuting denominators alone do not guarantee that every order
is admissible. For $a=(1/2,1/2,1/3)$ take $f_{1j}=E_{j1}$ with
parameter $-a_j$, $j=2,3$. Starting with $12$ terminates at
residues $(0,0,1/3)$. Starting with $13$ leaves $12$ available
with the indicated parameter, since bijectivity lets us take
$p_2=a_2$. The terminal residues are then $(1/3,0,0)$.
The two support cosets differ.

\subsection{One localization for a complete reduction}

For finite-dimensional simple Lie algebras, Mathieu constructs
commuting root bases in \cite[Lemmas~4.1 and~4.4]{M} and obtains
polynomial traces by localization in the proof of
\cite[Lemma~4.5]{M}. Here the weight multiplicities need only
be constant on each translate of $\Z B(M)$ in $M$. During the
reduction they can drop. We track the weights at which the
original multiplicity is attained.

For a basis $\Gamma$ of a root lattice with commuting denominators
$f_\gamma$, let $D_\Gamma$ invert them all. For
$\xi=\sum_{\gamma\in\Gamma}y_\gamma\gamma$ put
\[
 D_\Gamma^\xi N=
 \Bigl(\prod_{\gamma\in\Gamma}\Phi_{f_\gamma}^{y_\gamma}\Bigr)D_\Gamma N .
\]
The order is immaterial. We take the empty product to be the identity.

\begin{theorem}[Simultaneous localization]\label{gen:simultaneous}
For any complete reduction \eqref{gen:chain} put $N=M_s$,
$B=B(M)$ and $\xi=\sum_{j=1}^s x_j\alpha_j$.
The lattice $Q_B=\Z B$ has a basis $\Gamma\subseteq B$ for which
the $f_\gamma$ commute and act injectively on $N$. For every such
basis we have
\[
 M\simeq D_\Gamma^\xi N .
\]
Given $M$, the basis $\Gamma$ and the class of $\xi$ modulo $Q_B$
determine $N$ up to isomorphism. All terminal modules have the same
annihilator as $M$ in $U(\G)$.
\end{theorem}

\begin{proof}
Write $U=U(\G)$ and let $U_0$ be its zero-weight subalgebra for
the adjoint action of $\HH$. We first construct the basis. In
each component of $B$ the last denominator chosen there remains
injective on $N$, since the triples in all other components commute
with it by \eqref{loc:saturated-B}. Thus $-\theta$ is injective
for some long root $\theta$ in the component. Indeed, if all long roots
acted locally nilpotently, so would every short root $\beta$.
Choose a long root $\rho$ with $(\rho,\beta)>0$, possible since the
long roots span by irreducibility. Then $\rho-s_\beta\rho$ is
a positive multiple of $\beta$. Apply
Proposition~\ref{prop:two-root-closure} to the long roots
$\rho$ and $-s_\beta\rho$.

Choose a base containing $\theta$. For each other node take the
negative $\beta$ of the sum along the path from $\theta$ to that
node, omitting $\theta$. Successive partial sums are roots by the
root-string property. Since $\theta$ is long, $\beta(h_\theta)=1$.
Together with $\theta$ these roots form a lattice basis by
triangularity. If $-\beta$ is locally nilpotent, replace $\beta$
by $\theta-\beta=-s_\theta\beta$. Its negative is injective by
two-root closure, since the two negative roots sum to $-\theta$.
This replacement preserves the lattice basis. The only root
pairing to at least two with $h_\theta$ is $\theta$, and it cannot
be a sum of two other basis elements. By \eqref{loc:saturated-B}
the denominators commute, also across components.

Fix any such $\Gamma$. We compare weight multiplicities and traces.
Let $\mu\in\HH^*$, $d=\dim M_\mu$ and $u\in U_0$. Since the
root vectors for $B$ are bijective on $M$, every weight space
on $\mu+Q_B$ has dimension $d$. The trace of $u$ there extends
to the polynomial
\[
 p\Bigl(\mu+\sum_{\gamma\in\Gamma}z_\gamma\gamma\Bigr)
 =\operatorname{tr}_{M_\mu}
   \left(\Bigl(\prod_{\gamma\in\Gamma}
       \Theta_{z_\gamma}^{f_\gamma}\Bigr)(u)\right).
\]
This follows from \eqref{loc:theta} and conjugation at integral
parameters.

Set $\xi_j=\sum_{i=1}^j x_i\alpha_i$ and $\xi_0=0$. We claim that
on $\mu-\xi_j+Q_B$ the multiplicities in $M_j$ are at most $d$,
at least one equals $d$, and at every point of equality the trace
of $u$ is still given by $p$ at that point. The assertion holds
for $j=0$. Suppose it holds at $j-1$. The embedding
$M_j\subseteq\Phi_{f_{\alpha_j}}^{-x_j}M_{j-1}$ gives the bound.
Choose a weight space of dimension $d$ in the indicated coset
of the twist. The twist is the localization of $M_j$ at
$f_{\alpha_j}$, so a single sufficiently large power of this
operator moves an entire basis into $M_j$. It is invertible on
the twist and shifts the weight by an element of $Q_B$. This
gives equality somewhere, also clear when $d=0$.

Now suppose equality holds at $\nu-x_j\alpha_j$, so the entire
twisted space coming from $(M_{j-1})_\nu$ occurs. Write
$f=f_{\alpha_j}$. The polynomial
$\operatorname{tr}_{(M_{j-1})_\nu}\Theta_t^f(u)$ equals
$p(\nu+t\alpha_j)$ at every integer $t$, since $f$ is bijective
on $M_{j-1}$ and the preceding claim applies along the whole
string. Substituting $t=-x_j$ proves the induction.

Choose a point $\nu$ of equality at the last stage.
The injective denominators give multiplicity $d$ in $N$ throughout
the grid $\nu-\sum_{\gamma\in\Gamma}\Z_{\ge0}\gamma$.
In $D_\Gamma N$ all multiplicities on the final coset agree by
bijectivity, and none exceeds $d$, since a common denominator
moves any finite independent set in one weight space into $N$.
Thus the weight spaces of $N$ and $D_\Gamma N$ coincide on the
grid. Their traces there are $p$. Applying the same trace formula
to $D_\Gamma N$ gives a polynomial on $\mu+\C Q_B$. The grid
contains an infinite arithmetic progression in each independent
coordinate, so successive univariate interpolation identifies this
polynomial with $p$. Twisting by $\xi$ moves the space at
$\mu-\xi$ to $\mu$ and evaluates the polynomial at $\mu$. This
proves equality of dimensions and traces for every $\mu$
and $u$.

To pass from traces to modules, take $\mu$ with $d>0$ and
write $W=D_\Gamma^\xi N$.
The space $M_\mu$ is simple over $U_0$, since for $0\ne v\in M_\mu$
we have $Uv=M$ and hence $U_0v=M_\mu$. Pass to the finite-dimensional
image of $U_0$ on $M_\mu\oplus W_\mu$. A lift of the identity of
one simple block modulo the radical has trace equal to the
dimension of the corresponding simple module times its composition
multiplicity. Equality of traces therefore gives $W_\mu$ the
single composition factor $M_\mu$, with multiplicity one. Hence
$W_\mu\simeq M_\mu$. The induced module $U\otimes_{U_0}M_\mu$ is
graded by root weights, and its $\mu$-space is the simple
$U_0$-module $M_\mu$. Every proper submodule misses this generating
space, so it has unique simple quotient $M$. Its nonzero quotient
$UW_\mu$ therefore maps onto $M$. Equality of all weight
dimensions forces $UW_\mu=W\simeq M$.

Integer changes of the coordinates of $\xi$ give inner twists.
Untwisting recovers $D_\Gamma N$, whose unique simple submodule
is $N$ by the intersection argument of
Proposition~\ref{loc:uniqueness}. Finally, two-sided annihilators
are stable under $\ad f_\gamma$. Moving their elements past the
inverse denominators and applying \eqref{loc:theta} shows that
they still annihilate after localization and twisting. Untwisting
and restricting gives the reverse inclusion.
\end{proof}

\section{Recovering a period from the highest space}
\label{sec:bounded-imaginary-revision}\label{gen:section}

At the end of Theorem~\ref{gen:finite-reduction} we have a highest
space for an imaginary Borel. The Cartan modes commute at level
zero and will supply our period. We must first see what happens
when the highest space is concentrated in one degree.

\subsection{A highest space of dimension one}
\label{app:imaginary-example}

Put $\mathfrak g=\mathfrak{sl}_2$,
$U=U(\mathfrak g\otimes\mathbb C[t,t^{-1}])$, and write
$e_n=e\otimes t^n$, $f_n=f\otimes t^n$, and $h_n=h\otimes t^n$.

Let $M(\lambda)$ be the induced loop-algebra module generated by $v$
with
\[
 e_nv=0,\qquad h_nv=\lambda\delta_{n,0}v\quad(n\in\mathbb Z).
\]
PBW identifies $M(\lambda)$ with the polynomial algebra
$\mathbb C[z_j\mid j\in\mathbb Z]$, where $v=1$. The action is
\begin{align}
 f_nP&=z_nP,\notag\\
 h_nP&=\lambda\delta_{n,0}P
          -2\sum_j z_{n+j}\partial_jP,\label{loc:polynomial-model}\\
 e_nP&=\lambda\partial_{-n}P
          -\sum_{i,j}z_{n+i+j}\partial_i\partial_jP.\notag
\end{align}
Each sum is finite on every polynomial. With $Dv=0$ the degree
of $z_j$ is $j$. The monomials $z_jz_{-j}$, $j\ge1$, are linearly
independent in a single full weight space. This example lies outside
$\Wfin$ and illustrates what localization can preserve on restriction
to the loop algebra.

Futorny, Grantcharov and Martins realize the reduced imaginary Verma
module by these polynomials~\cite[Theorem~3.5]{FGM}. Under
\eqref{loc:theta}, the vector \(v^{[x]}\) represents the formal
power \(f_0^{-x}v\). Thus the formal exponent \(z\) in their
polynomial model is \(-x\), and \(J=\lambda\). Their conditions
\(z,z-J\notin\mathbb Z\)~\cite[Theorem~6.5(ii)]{FGM} become
\(x,\lambda+x\notin\mathbb Z\). For $\lambda\ne0$ we prove
simplicity on restriction to the loop algebra under these
conditions (cf.~\cite[Proposition~3.38]{DG}).

\begin{lemma}
\label{loc:imaginary-simple}
If $\lambda\ne0$, then $M(\lambda)$ is simple as a module over the
loop algebra $\mathfrak{sl}_2\otimes\mathbb C[t,t^{-1}]$.
\end{lemma}

\begin{proof}
First suppose that $e_nP=0$ for every $n$. Let $I$ be a finite set of
indices containing all variables of $P$. For $n$ sufficiently large,
$-n\notin I$ and all indices $n+i+j$, with $i,j\in I$, lie outside $I$.
The variables $z_{n+s}$ for distinct sums $s=i+j$ are algebraically
independent over $\mathbb C[z_i\mid i\in I]$. Formula
\eqref{loc:polynomial-model} therefore gives
\[
 \sum_{i+j=s}\partial_i\partial_jP=0
 \quad\hbox{for every }s.
\]
Returning to the formula for arbitrary $n$, we obtain
$\lambda\partial_{-n}P=0$. Since $\lambda\ne0$, $P$ is constant.
Now take a nonzero polynomial of least total degree in a nonzero
submodule. Each $e_n$ lowers total degree, so all $e_n$ must kill this
polynomial. It is a nonzero constant by the preceding argument, and
the operators $f_n$ then generate the entire polynomial algebra.
\end{proof}

\begin{proposition}
\label{loc:imaginary-twist-simple}
Suppose that $\lambda\ne0$, $x\notin\mathbb Z$, and
$\lambda+x\notin\mathbb Z$. Then $D_{f_0}^xM(\lambda)$ is simple
as a module over the loop algebra.
\end{proposition}

\begin{proof}
Put $f=f_0$ and $u=v^{[x]}$. By \eqref{loc:sl2-f} the entire
string satisfies
\[
 e_0f^nu=(n-x)(\lambda+x-n+1)f^{n-1}u\qquad(n\in\Z).
\]
Both coefficients are nonzero, so any point of the string
generates it, hence the module by PBW and commutativity of the
$f_j$. By Lemma~\ref{loc:imaginary-simple} the localization is
simple over $U_f$, and twisting preserves this. Thus every nonzero
$U$-submodule contains $f^nu$ for some $n$ by clearing a left
denominator.
\end{proof}

\subsection{The Cartan character}
Return to $\G$ at level zero. Put $A=\C[t,t^{-1}]$ and let
$\sigma$ act simultaneously on $\g$ and by $t\mapsto\zeta t$ on $A$.
The horizontal grading of Section~\ref{sec:simultaneous-localization} is
a regular grading of $\g$. Indeed a regular invariant point
exists by averaging in the pinned chamber, so every absolute
root restricts to a nonzero folded root or a double.
Thus any chamber of $\g^\sigma$ gives, by an interior integral
$H\in\mathfrak h_0$, a $\sigma$-stable choice
$\mathfrak n^\pm=\bigoplus_{\pm\beta(H)>0}\g_\beta$.
Taking twisted loops gives exactly the full imaginary Borel
\[
 \mathfrak p=(\mathfrak a\rtimes\C D)\oplus\mathfrak n^+_\sigma,
 \quad\mathfrak a=L(\hc,\sigma),\quad
 \mathfrak n^\pm_\sigma=L(\mathfrak n^\pm,\sigma).
\]
For a simple $\mathfrak a\rtimes\C D$-weight module $T$ with
finite-dimensional $\hc_0\oplus\C D$-weight spaces put
$M(T)=V_{\mathfrak p}(T)$ as in Section~\ref{loc:section}.
The top embeds in $M(T)$ and is its entire highest layer.
Thus Theorem~\ref{fc:restriction} applies both to $T$ for the
abelian loop algebra and to $M(T)$ for $\mathfrak l$.

Choose $0\ne v_0\in T$ with $Dv_0=bv_0$. In the highest-space
calculation we replace $T$ and $M(T)$ by $T[-b]$ and $M(T)[-b]$.
Undoing this normalization replaces $W_j(E,u;0)$ by $W_j(E,u;b)$.
By cyclicity,
$T=U(\mathfrak a)v_0$ is the regular module of the commutative
image of $U(\mathfrak a)$, hence of its own endomorphism ring
over $\mathfrak a$. Theorem~\ref{fc:restriction} for this abelian
loop gives $T=\C v_0$ ($r=0$) or, by powers of the least period of degree $r>0$,
\begin{equation}\label{eq:B-top}
 T=\bigoplus_{k\in r\Z}\C v_k,\qquad Dv_k=kv_k,\qquad
 (h\otimes t^n)v_k=\phi(h\otimes t^n)v_{k+n},
\end{equation}
where we put $v_i=0$ for $i\notin r\Z$ and
$\phi(h\otimes t^n)=0$ for $r\nmid n$.
For $r=0$ let $\phi$ be the degree-zero character, extended by
zero in every other degree.

For $r>0$ write $h=\sum_{i\in\Z/q\Z}h_i$ with
$h_i\in\hc_i=\hc\cap\g_i$. Call $\phi$ \emph{exponential-polynomial}
if for each $h\in\hc$ the sequence
$n\mapsto\phi(h_{\bar n}\otimes t^n)$ is a finite sum of terms
$p(n)a^n$ with $p\in\C[X]$ and $a\ne0$.

\begin{lemma}\label{lem:B-recurrence}
If $M(T)$ has finite-dimensional weight spaces, then either $M(T)$
is one-dimensional or $r>0$ and $\phi$ is exponential-polynomial.
More precisely, there is a polynomial $P(t)$ with $P(0)\ne0$,
invariant under $t\mapsto\zeta t$, such that
\begin{equation}
 \phi\bigl((\mathfrak h\otimes P(t)A)^\sigma\bigr)=0.
 \label{eq:B-ann}
\end{equation}
\end{lemma}

\begin{proof}
Suppose $r=0$. If the horizontal weight of $v_0$ is nonzero, choose
a positive root of $\g^\sigma$ with nonzero coroot value. The
rank-one loops in $t^q$ generate on $v_0$ a nonzero quotient of
the simple module of Lemma~\ref{loc:imaginary-simple}. The vectors
$f_{qj}f_{-qj}v_0$, $j\ge1$, are therefore independent in one
full weight space, a contradiction. Thus the horizontal weight is
zero. The one-dimensional module with trivial loop action is then
a quotient of the induced module, so it is the simple head.

For $r>0$, the shift $Jv_k=v_{k+r}$ extends to $1\otimes J$ on
the induced module. This invertible loop map is homogeneous, so it
preserves the unique maximal graded submodule and descends to $M(T)$.
Any period of $M(T)$ preserves the primitive space $T$. Its degree
therefore lies in $r\Z$, proving that $J$ is a least period.
Even before imposing finite multiplicities, Theorem~\ref{fc:restriction}
applies by the one-dimensional top weight spaces. Hence
$E=M(T)/(J-1)M(T)$ is a simple highest-weight loop module
with character $\phi$ by \eqref{eq:B-top}.
Under the finiteness hypothesis its horizontal spaces are finite
sums over one period. Proposition~\ref{fc:cofinite-annihilator}
gives \eqref{eq:B-ann} with $P(t)=P_0(t^q)$. This annihilates
the zero-extended sequences under translation, so Jordan form
of the invertible shift gives the assertion.
\end{proof}

\subsection{A finite current quotient and its loop realization}

\begin{lemma}\label{lem:B-loop-realization}
Assume $r>0$ and \eqref{eq:B-ann}. There is a simple highest-weight
$\mathfrak l$-module $E$ with highest vector $v$ satisfying
$av=\phi(a)v$ for $a\in\mathfrak a$. It factors through a
finite-dimensional quotient
\begin{equation}
 \mathfrak l/(\mathfrak g\otimes PA)^\sigma
     \simeq \bigoplus_{j=1}^{s}
             \mathfrak g\otimes\mathbb C[u]/(u^{d_j}).
 \label{eq:B-current}
\end{equation}
Moreover,
\begin{equation}
 \mathscr L(E;0)=E\otimes\mathbb C[z,z^{-1}]
      =\bigoplus_{i=0}^{r-1}W_i,
 \qquad
 W_i=U(\widetilde{\mathfrak l})(v\otimes z^{-i}),
 \label{eq:B-loop-sum}
\end{equation}
where each $W_i=z^{-i}W_0$ is simple and $W_0\simeq M(T)$.
Multiplication by $z^{-i}$ intertwines $\mathfrak l$ and lowers
the $D$-eigenvalue by $i$.
In particular,
\begin{equation}
 M(T)\text{ is bounded }
 \quad\Longleftrightarrow\quad
 E\text{ has uniformly bounded }\mathfrak h_0\text{-weight spaces}.
 \label{eq:B-bounded-equivalence}
\end{equation}
\end{lemma}

\begin{proof}
As in the preceding proof take $E=M(T)/(J-1)M(T)$.
By \eqref{eq:B-ann} the character $\phi$ descends to the Cartan
of \eqref{eq:B-current}. Here $a_j$ runs over representatives
of the $\zeta$-orbits of zeros of $P$, with multiplicities $d_j$,
by the Chinese remainder theorem (see \eqref{fcm:crt}).
Take the simple highest quotient for this character on the finite
quotient and inflate it to $\mathfrak l$. It is isomorphic to $E$,
since every proper submodule of the universal highest module
misses its one-dimensional top. PBW gives finite horizontal
multiplicities because the finitely many lowering generators
have strictly negative $H$-height.
Proposition~\ref{fc:period-quotient}
gives $M(T)=W_0(E,u;0)$ with $u$ fixing the highest vector $v$.
Its translates $W_i(E,u;0)$ give \eqref{eq:B-loop-sum}.
Their sum in one degree gives \eqref{eq:B-bounded-equivalence}
with a factor of at most $r$ between bounds.
\end{proof}

\begin{corollary}\label{cor:B-finite-criterion}
Apart from the one-dimensional modules, $M(T)$ has
finite-dimensional full weight spaces if and only if $r>0$
and $\phi$ is exponential-polynomial.
\end{corollary}

\begin{proof}
Apply Lemmas~\ref{lem:B-recurrence} and~\ref{lem:B-loop-realization}.
For sufficiency, the product of the recurrences on an eigenbasis
and all their $\zeta$-rotations gives \eqref{eq:B-ann}.
\end{proof}

For the exponential-polynomial criterion compare
\cite[Proposition~4.41(i)]{DG}. In the untwisted case it follows
from the highest-weight theory of Batra, Guo, Lu and Zhao~\cite{BGLZ}.
Chen, Huang and Zhou state it for Chari's category
$\widetilde{\mathcal O}$ in \cite[Proposition~7.2]{CHZ}.
For $\mathfrak{sl}_2$, Wilson gives the loop decomposition
\eqref{eq:B-loop-sum} in \cite[Theorem~4.4]{W}, and Chen, Gao and
Tan give explicit realizations in \cite[Theorem~6.4]{CGT}.

\subsection{The multiplicities at a multiple point}
The polynomial factors in exponential-polynomial sequences can
affect the multiplicities. We shall use this rank-one case of
Wilson's criterion~\cite{WilsonTakiff} twice, first to compute
the row in the introduction and then to test a local parabolic.

\begin{lemma}\label{lem:B-takiff-sl2}
Let
$\mathfrak s_N=\mathfrak{sl}_2\otimes\mathbb C[u]/(u^{N+1})$,
where $N\ge1$. A Verma module for $\mathfrak s_N$ whose highest
character satisfies
$\lambda(h\otimes u^N)\ne0$ is simple. Its weight space at
distance $k\alpha$ from the highest weight has dimension
$\binom{k+N}{N}$.
\end{lemma}

\begin{proof}
PBW gives $\C[f_0,\ldots,f_N]v$ with $f_i=f\otimes u^i$, hence
the count. In a nonconstant polynomial take the least index $i$
present. Commuting $e\otimes u^{N-i}$ through the monomials
gives $\lambda(h\otimes u^N)\partial_{f_i}$ up to terms lowering
the $f_i$-degree by two, since only $f_i$ contributes a bracket
and $[h\otimes u^N,f_i]$ vanishes unless $i=0$. The derivative of
the leading term in $f_i$ cannot cancel. The result is nonzero
and has smaller total degree. Iteration gives $v$.
\end{proof}

\subsection{Transporting a degree period}

A period of degree $r$ on $T$ is precisely an affine isomorphism
$T\to T[-r]$.
\begin{lemma}\label{gen:period-localization}
Let $T$ be a level-zero affine module and let $f$ be a
degree-zero real-root vector acting injectively on $T$.
Every period on $T$ extends to a period of the same degree on
$D_f^xT$ for every $x\in\C$. If $T$ is simple, the two groups
of period degrees coincide. Both assertions hold for any finite
commuting set of such denominators.
\end{lemma}

\begin{proof}
Localization and twisting commute with degree shifts, proving
extension. Conversely a period commutes with the denominators
and their inverses, hence survives untwisting. If $T$ is simple,
it is the unique simple affine submodule of its localization by
denominator clearing. A homogeneous invertible loop map takes
this submodule to a simple affine submodule, hence to itself.
\end{proof}

\begin{proposition}\label{gen:coefficient-localization}
For any $\mathfrak l$-module $V$ on which a degree-zero
real-root element $f$ acts injectively,
\begin{equation}\label{gen:whole-loop-localization}
 D_f^x\mathscr L(V;b)\simeq
          \mathscr L(D_f^xV;b).
\end{equation}
This isomorphism commutes with multiplication by $z$.
If an ideal $I\subseteq\mathfrak l$ annihilates $V$, it
also annihilates $D_f^xV$.
\end{proposition}

\begin{proof}
Both localization and twisting act on the coefficient in each
degree since $f$ has degree zero, giving \eqref{gen:whole-loop-localization}
equivariantly for $z$. They preserve annihilating ideals by
$\ad f$-stability in clearing denominators and in \eqref{loc:theta}.
\end{proof}

\begin{theorem}\label{gen:delooping}
Let $M\in\Wfin$ be simple and $\delta$-bounded, with nontrivial
action of the derived algebra. Then $M$ has level zero and
a positive period. It is a simple component $W_j(E,u;b)$
as in Theorem~\ref{fc:components}, where $E$ is a simple module
over a finite current quotient and has finite-dimensional
$\hc_0$-weight spaces. The least positive period degree is constant
along a complete reduction. If we transport a fixed least period $P$
along the reduction and take the coefficient at $P=1$ at each stage,
the minimal current quotient is also unchanged.
\end{theorem}

\begin{proof}
Proposition~\ref{prop:bounded-level-zero} gives level zero.
Take a complete reduction \eqref{gen:chain} ending at $N=M_s$.
The last denominator acts injectively on $N$ if $s>0$, so in
all cases $N$ has nontrivial loop action. Its least period from
Lemma~\ref{lem:B-recurrence} remains minimal at each step back
to $M$ by Lemma~\ref{gen:period-localization}. Now apply
Theorem~\ref{fc:periodic-exhaustion}.

More precisely, write $M=FN$ for one reconstruction step,
or for the simultaneous reconstruction of
Theorem~\ref{gen:simultaneous}. If $P$ is the transported period
and $R=\C[P,P^{-1}]$, then, on forgetting $D$,
\[
 F(N\otimes_R X)\simeq M\otimes_R X
\]
for any $R$-module $X$. Indeed the denominators have degree zero,
so this is associativity of tensor products with a twisted
localization bimodule. Taking ideals for $X$ identifies the
submodule lattices by Theorem~\ref{fc:restriction}. Taking
$X=R/(P-1)$ transports the coefficients. Each denominator is
injective on the coefficient of $N$ since it preserves each degree
in one period. By Proposition~\ref{gen:coefficient-localization}
its loop annihilator still acts trivially after localization and
twisting. Conversely an ideal annihilating the new coefficient
annihilates its untwist by the same proposition, since the
denominators are now invertible. Restricting to the original
coefficient gives the reverse inclusion of annihilators. This
proves invariance of the minimal current quotient.
\end{proof}

\begin{corollary}\label{gen:integrable-level-zero}
Every simple integrable level-zero affine module with nonzero
loop action and finite-dimensional full weight spaces is a simple component
of $\mathscr L(E;b)$ for finite-dimensional simple finite-current
data $E$. This statement does not assume $\delta$-boundedness
in advance.
\end{corollary}

\begin{proof}
By Lemma~\ref{bnd:integrable-levi} the horizontal support is
finite and the primitive top gives $M=M(T)$. Lemma~\ref{lem:B-recurrence} supplies a positive period.
Its coefficient in Theorem~\ref{fc:periodic-exhaustion} has
finite weight spaces on that finite support.
\end{proof}

\begin{proof}[Proof of Theorem~\ref{main:growth}]
At nonzero level apply Proposition~\ref{prop:bounded-level-zero}
and note that $p(n)\ge n$ for $n\ge1$ by considering the partitions
$(j,1^{n-j})$, $1\le j\le n$.
At level zero an integrable module has a period by
Corollary~\ref{gen:integrable-level-zero}. For a nonintegrable
module apply Theorem~\ref{glob:parabolic-dichotomy}.
In the mixed case Corollary~\ref{growth:mixed} gives the bound
with $c=1/d$. In the pure case Theorem~\ref{gen:delooping} gives
a period.
A period bounds the multiplicities on every line, so the two
cases are disjoint. The last assertion is Theorem~\ref{fc:restriction}.
\end{proof}

\section{The local parameters of a finite current quotient}
\label{sec:finite-current-coefficients}

Write $A_d=\C[u]/(u^d)$, where $d\geq1$. We first take weights
for $\hc\otimes1$ in $\g\otimes A_d$. Lau's parabolic reduction
\cite[Theorem~2.9]{Lau} recovers a simple current module with
finite-dimensional weight spaces from a bounded simple Levi module.
We give the reduction for $A_d$ using the constant roots and describe
the resulting parameters. The distinction between the derived algebra
of the Levi and its centre is important. The former acts on the
inducing module by evaluation at $u=0$. The latter acts by a character of its
current algebra, which can have nonzero higher jets.

\subsection{Two facts about the inducing module}

\begin{lemma}\label{fcm:tensor-factorization}
Let $\mathfrak a=\bigoplus_{i=1}^s\mathfrak a_i$, where each
$\mathfrak a_i$ has a finite-dimensional splitting toral subalgebra
$\mathfrak t_i$. Every simple $\mathfrak a$-module $V$ that is a
$\bigoplus_i\mathfrak t_i$-weight module with finite-dimensional
weight spaces has the form
\[
 V\simeq V_1\otimes\cdots\otimes V_s.
\]
Each $V_i$ is a simple $\mathfrak t_i$-weight module for
$\mathfrak a_i$ with finite-dimensional weight spaces. Its
isomorphism class is determined by $V$ and the labelled summand
$\mathfrak a_i$.
\end{lemma}

\begin{proof}
Put $U_i=U(\mathfrak a_i)$ and $A_i=(U_i)_0$. Among all nonzero
joint weight vectors choose $v$ minimizing $\sum_i\dim A_iv$.
If $0\ne w=av$ with $a\in A_i$, then $A_iw\subseteq A_iv$ and
$A_jw=aA_jv$ for $j\ne i$. Minimality gives $A_iw=A_iv$, so
$A_iv$ is simple over $A_i$.

This is the $\mathfrak t_i$-weight space of $v$ in $V_i=U_iv$.
A proper submodule of $V_i$ misses that weight. Acting by all the
other summands cannot restore it, so simplicity of $V$ forces the
submodule to be zero. Each weight space of $V_i$ lies in a joint
weight space of $V$. In particular every endomorphism of $V_i$
has an eigenvalue and hence is scalar. The density theorem now
gives simplicity of $\bigotimes_i V_i$. The map
\[
 x_1v\otimes\cdots\otimes x_sv\longmapsto x_1\cdots x_sv
 \qquad(x_i\in U_i)
\]
is well defined by commutativity of the summands and is nonzero.
It is therefore an isomorphism. The restriction to $\mathfrak a_i$
is a direct sum of copies of $V_i$, proving uniqueness.
\end{proof}

\begin{lemma}\label{fcm:bounded-kills-jets}
Let $\mathfrak a$ be finite-dimensional and semisimple. Every
simple weight module for $\mathfrak a\otimes A_d$ with uniformly
bounded multiplicities for the constant Cartan is annihilated by
$\mathfrak a\otimes uA_d$.
\end{lemma}

\begin{proof}
Apply Lemma~\ref{fcm:tensor-factorization} to the simple summands
of $\mathfrak a$ tensored with $A_d$. Fixing weight vectors in all
but one factor bounds the multiplicities of the remaining factor.
By Britten--Lau--Lemire~\cite[Theorems~4.5 and~4.6]{BLL} it is an
evaluation module. The only maximal ideal of $A_d$ is $uA_d$.
\end{proof}

\subsection{The local classification}

Choose a parabolic root set $P$ of $\g$ with parabolic subalgebra
$\mathfrak p=\mathfrak l\oplus\mathfrak n^+$ and write
\[
 \mathfrak l=\mathfrak z\oplus\bigoplus_i\mathfrak l_i,
 \qquad \mathfrak z=Z(\mathfrak l),
\]
where the $\mathfrak l_i$ are simple. Choose a character
$\chi\in(\mathfrak z\otimes A_d)^*$ and a simple ordinary
$\mathfrak l_i$-module $N_i$ for each $i$. We allow the following
two choices of $N_i$.
\begin{enumerate}
\item A finite-dimensional module is specified by a dominant
integral highest weight for a chosen base.
\item A cuspidal module has type $A$ or $C$. In Mathieu's
parametrization~\cite{M} choose a component $\kappa$ of the graph
of Theorem~8.6 in type $A$ or Theorem~9.3 in type $C$. For the
corresponding irreducible semisimple coherent family
$\mathcal C_\kappa$, choose a coset
$\tau\in\hc_i^*/Q_i$ outside its singular set, where
$\hc_i=\hc\cap\mathfrak l_i$ and $Q_i$ is its root lattice.
Then $N_i=\mathcal C_\kappa[\tau]$. Propositions~4.8 and~5.4
of~\cite{M} give uniqueness and simplicity of the whole coset
summand. Theorem~10.2 there gives the excluded cosets, with
$\mathfrak{sl}_2$ treated in the remark on p.~574.
\end{enumerate}

Let $\mathfrak l_i\otimes A_d$ act on $N_i$ by evaluation at zero.
Extend the resulting simple Levi module
$N=\C_\chi\otimes\bigotimes_i N_i$ by zero on
$\mathfrak n^+\otimes A_d$. Write
\begin{equation}\label{fcm:local-head}
 E(P,N,\chi;d)=
 V_{\mathfrak p\otimes A_d}^{\g\otimes A_d}(N)
\end{equation}
for the unique simple quotient of the induced module. Call the
datum \emph{canonical} if $f_\beta\otimes1$ is injective on this
quotient for each root $\beta$ of $\mathfrak n^+$, where
$0\ne f_\beta\in\g_{-\beta}$. Propositions~\ref{cur:omitted-simple-tests}
and~\ref{cur:standard-graph-test} decide this condition directly
from the diagram, one weight of $N$, and $\chi$.

\begin{theorem}\label{fcm:local-classification}
For fixed $d$, the canonical data parametrize the simple
$\hc\otimes1$-weight modules over $\g\otimes A_d$ with
finite-dimensional weight spaces. Two such data give isomorphic
modules exactly when their parabolic root sets and central
characters agree and their corresponding labelled factors $N_i$
are isomorphic.
\end{theorem}

\begin{proof}
Partition the constant roots of a simple module $V$ into $F$
and $I$ as in Lemma~\ref{lem:root-dichotomy}. This works because
the constant root vectors are ad-locally nilpotent on $\g\otimes A_d$.
The constant triples give \eqref{eq:shadow-support-properties},
\eqref{eq:injective-cone} and Proposition~\ref{prop:two-root-closure}.

Now apply the finite root system argument in the proof of
Proposition~\ref{prop:compatible-parabolic}. It uses only these
closure properties and reflection invariance at integrable roots.
Thus $P=F\cup(-I)$ is parabolic, with one type on each Levi
component and opposite types on the two nilradicals. If one
type is absent, $P$ is the whole root system.

For $\lambda\in\Supp V$, Lemma~\ref{lem:finite-support-cone}
applied to the positive nilradical roots gives a weight maximal
in their cone above $\lambda$. Its weight space is killed by
$\mathfrak n^+\otimes A_d$, since all modes of a root have the
same constant weight. As in Theorem~\ref{thm:parabolic-reduction-corrected},
$N=V^{\mathfrak n^+\otimes A_d}$ is simple over the Levi and
$V$ is the simple head induced from $N$.

Every central current on $N$ has an eigenvalue on a nonzero
finite-dimensional weight space and hence acts by a scalar.
Apply Lemma~\ref{fcm:tensor-factorization} to the derived summands
of the Levi tensored with $A_d$. For an injective component,
injections in both directions give constant multiplicity throughout
the root-lattice coset. For an integrable component, the finite
root strings make every root mode locally nilpotent. Cartan modes
preserve finite-dimensional weight spaces. An ordered PBW basis
therefore generates a finite-dimensional space from one vector,
since there are only finitely many modes and each successive
operator acts locally finitely. Lemma~\ref{fcm:bounded-kills-jets}
now gives exactly the ordinary factors listed above.

Conversely, the prescribed $N$ is simple by density. For an integral
parabolic grading, there are finitely many PBW monomials of each
degree in the opposite nilradical tensored with $A_d$. For a
given weight, the degree is fixed and each monomial uses only one
weight space of $N$. Thus even the induced module has finite
multiplicities. In the simple head, the embedded top determines
the types of the Levi roots by the root dichotomy. Positive
nilradical operators raise degree and hence act locally nilpotently.
For canonical data the opposite constant operators are injective,
so $F\cup(-I)$ recovers $P$. Taking invariants recovers $N$,
and Lemma~\ref{fcm:tensor-factorization} recovers the labelled
factors. The converse is immediate from induction.
\end{proof}

\begin{remark}[Minimal jet orders]\label{fcm:minimal-jets}
A nontrivial local factor has minimal order $d$ precisely when
$d=1$ or $\chi|_{\mathfrak z\otimes u^{d-1}}\ne0$. Indeed, for
$d>1$ vanishing of this restriction lets the top descend to
$A_{d-1}$. Inflating the corresponding simple head gives the
original head by uniqueness. A nonzero last jet prevents descent
already on the top. Every ideal of $\g\otimes A_d$ is of the form
$\g\otimes J$ for an ideal $J$ of $A_d$, by the constant adjoint
action and closure under brackets. Every nonzero $J$ contains
$u^{d-1}$. Thus a nontrivial factor of minimal order is faithful.
We omit trivial factors when listing the support points.

For example, take $\g=\mathfrak{sl}_2$, $d=2$, and a Borel top
$\C v$ with $\chi(h\otimes u)=1$. By Lemma~\ref{lem:B-takiff-sl2},
a special case of the criterion in~\cite{WilsonTakiff}, the Verma
module is simple. Its weight space at $\operatorname{wt}v-k\alpha$
has basis
\[
 (f\otimes1)^{k-i}(f\otimes u)^i v,\qquad 0\leq i\leq k .
\]
Every evaluation of $A_2$ kills $h\otimes u$, whereas
$(h\otimes u)v=v$. Under $t\mapsto1+u$ the highest character
takes the value $\chi(h\otimes1)+n$ on $h\otimes t^n$.
The coefficient annihilator in $\C[t,t^{-1}]$ is $((t-1)^2)$
by faithfulness. A tensor product of ordinary evaluations at
distinct points has radical coefficient annihilator. This gives a
counterexample to the evaluation assertion in
Theorem~4.3(ii) of \cite{Lau}, arXiv:1705.03989v1. The application
of the bounded evaluation theorem at the start of \S4 there requires
separate treatment of the Levi centre. A character of its current
algebra can be nonzero on $\mathfrak z\otimes uA_d$.

The single point $1$ has trivial rotation stabilizer, so the whole
loop module is simple by Theorem~\ref{fc:components}. Its multiplicity
at horizontal depth $k$ is $k+1$ in every Laurent degree.
\end{remark}

The converse of Theorem~\ref{fcm:local-classification} can fail
for an infinite-dimensional coefficient algebra. In the loop
algebra of $\mathfrak{sl}_2$ without $D$, take the one-dimensional
Borel top of Lemma~\ref{loc:imaginary-simple}, with $e_nv=0$ and
$h_nv=\lambda\delta_{n,0}v$ for $\lambda\ne0$. In the simple head
\[
 e_{-m}f_nv=\lambda\delta_{mn}v\qquad(m,n\in\Z).
\]
Thus the $f_nv$ are linearly independent in a single $\hc$-weight
space. The one-dimensional top is admissible, so the conclusion
of Theorem~3.2 of \cite{Lau}, arXiv:1705.03989v1, requires an
additional hypothesis. For $A_d$ the finite PBW count in
Theorem~\ref{fcm:local-classification} gives the required finiteness.

\subsection{Recovering the points and their local modules}

Let $B$ be the quotient of $L(\g,\sigma)$ associated to a cofinite
ideal of $\C[t,t^{-1}]$ invariant under $t\mapsto\zeta t$.
Choose one point $a_j$ from each orbit in its support, and denote
its multiplicity by $d_j$. With $u_j=t/a_j-1$, the Chinese
remainder theorem gives
\begin{equation}\label{fcm:crt}
 \begin{aligned}
 B&\simeq\bigoplus_{j=1}^s \g\otimes\C[u_j]/(u_j^{d_j}),\\
 x\otimes t^n&\longmapsto
   \bigl(a_j^n x\otimes(1+u_j)^n\bigr)_{j=1}^s
       \qquad(x\in\g_{\bar n}).
 \end{aligned}
\end{equation}
Negative powers are expanded in the local rings. Indeed the
invariance condition determines all jets on an orbit from the jet
at its representative. Interpolate the resulting jets and average
under the cyclic action to obtain a twisted current.

\begin{proposition}\label{fcm:coefficient-data}
Let $E$ be a simple $B$-module with finite-dimensional
weight spaces for the diagonal $\hc^\sigma$ and spanned by
these spaces. Then $E$ is a tensor product of the modules in
Theorem~\ref{fcm:local-classification}. Conversely, the product
is simple, and Theorem~\ref{cur:tensor-cone-criterion} characterizes
finiteness of its diagonal weight spaces.

With the loop coordinate fixed, the nontrivial factors of minimal
order are determined by the $L(\g,\sigma)$-module up to permutation
and change of orbit representatives. On replacing $a_j$ by
$\zeta^k a_j$, replace its local representation $\pi_j$ by
$\pi_j\circ(\sigma^k\otimes1)$.
\end{proposition}

\begin{proof}
The full direct-sum Cartan preserves each diagonal weight space.
Each nonzero such space contains a joint eigenvector. The joint
weight vectors span a submodule by the adjoint grading, so they
span the whole simple module. The joint weight spaces refine the
finite diagonal ones. Apply Lemma~\ref{fcm:tensor-factorization}.
Conversely, simplicity of the product follows by density since
the local modules have scalar endomorphisms.

After passing to minimal orders and removing trivial factors,
the representation is faithful on each summand of \eqref{fcm:crt}
by Remark~\ref{fcm:minimal-jets}. Bracketing a kernel element
with one summand shows that its component there is central and
hence zero. Thus the loop kernel recovers the minimal quotient.
Explicitly, for $0\ne x\in\g^\sigma$, the polynomials $p$ for which
$x\otimes p(t^q)$ belongs to the kernel form the ideal generated by
$\prod_j(X-a_j^q)^{d_j}$ in $\C[X]$. This recovers the orbits
and orders. With representatives chosen, the labelled modules
are unique by Lemma~\ref{fcm:tensor-factorization}. Changing $a_j$
to $\zeta^k a_j$ composes the quotient map at that point with
$\sigma^{-k}\otimes1$, proving the asserted transport.
\end{proof}

\section{The roots that determine multiplicities and canonicality}
\label{cur:section}

There are two questions about the data in \eqref{fcm:crt}. Which
products have finite multiplicities for the fixed Cartan? Which
local data are canonical? We answer the first by comparing roots
in the different factors and the second by examining the omitted
nodes in each diagram.

\subsection{The support of a local factor}

For a local datum let $A=A_d$, $\mathfrak q=\g\otimes A$, and
write $\mathcal M(N)=M_{\mathfrak p\otimes A}(N)$ for the induced
module and $E=\mathcal M(N)/Z(N)$ for its simple head, where
$Z(N)=Z_{\mathfrak p\otimes A}(N)$. Both modules have top $N$
and finite-dimensional $\hc\otimes1$-weight spaces, even before
imposing canonicality.

Let $R_{\rm cusp}$ be the union of the root systems of the cuspidal
Levi factors and put $Q_{\rm cusp}=\Z R_{\rm cusp}$. Take one weight
from each cuspidal factor and all weights from each finite-dimensional
factor. Adding the central weight $\chi|_{\mathfrak z\otimes1}$
to the sums of these choices gives a finite set $\mathcal F$.
Both signs of every cuspidal root act injectively on $N$, so
\begin{equation}\label{cur:top-support}
 \Supp N=\bigcup_{\nu\in\mathcal F}(\nu+Q_{\rm cusp}).
\end{equation}
The higher jets of $\chi$ do not enter this formula. For ordinary
simple weight modules the support is a finite union of translates
of the monoid generated by the injective roots
\cite[Proposition~1.3(i)]{M}. We identify the translates for the
local current modules.

\begin{proposition}\label{cur:exact-support}
For a canonical datum with positive nilradical roots $R_{\rm nil}^+$,
\begin{equation}\label{cur:support-equality}
 \Supp E=\Supp N-\sum_{\beta\in R_{\rm nil}^+}\Z_{\geq0}\beta .
\end{equation}
In particular, put
\[
 \Gamma=Q_{\rm cusp}-\sum_{\beta\in R_{\rm nil}^+}\Z_{\geq0}\beta,
 \qquad
 C=\mathbb R Q_{\rm cusp}
              -\sum_{\beta\in R_{\rm nil}^+}\mathbb R_{\geq0}\beta .
\]
Then
\begin{equation}\label{cur:finite-monoid-support}
 \Supp E=\bigcup_{\nu\in\mathcal F}(\nu+\Gamma).
\end{equation}
The monoid $\Gamma$ is generated by the negatives of the nilradical
roots and both signs of the cuspidal simple roots. Each generator
is the weight of an injective constant root operator on $E$.
The recession cone of the real convex hull of $\Supp E$ is $C$.
\end{proposition}

\begin{proof}
PBW gives inclusion from left to right in
\eqref{cur:support-equality}. Starting at a nonzero top vector,
any successive applications of the indicated negative root operators
give a nonzero vector, proving equality. The cuspidal operators
remain injective by the root dichotomy. Now use \eqref{cur:top-support}.
The monoid is the linear image of an integer orthant, whose convex
hull is the real orthant. Thus $\operatorname{conv}\Gamma=C$.
After translating by a weight, the support hull in the real root
space is the sum of a compact polytope and the closed cone $C$,
so its recession cone is $C$.
\end{proof}

\subsection{Restriction to a diagonal torus}

Take canonical factors $E_j$ with sets $\mathcal F_j,\Gamma_j,C_j$
as above. Keep the roots in their original coordinates, since the
parabolics $P_j$ may differ. For the Lie algebra $\hc_0\subseteq\hc$
of an algebraic subtorus, the map on joint weights is
\[
 L(x_1,\ldots,x_s)=\sum_j x_j|_{\hc_0}.
\]
It is rational on the real root spaces with their root lattices.
Set $U=\prod_j\mathbb R Q_{{\rm cusp},j}$. List the positive
nilradical roots as $b_1,\ldots,b_m$, each in its own summand of
the direct sum of root spaces. Write $\overline{L b_i}$ for the
image of $L b_i$ modulo $L(U)$.

\begin{theorem}\label{cur:tensor-cone-criterion}
The diagonal $\hc_0$-weight spaces of $\bigotimes_j E_j$ are
finite-dimensional if and only if
\begin{equation}\label{cur:no-positive-kernel}
 (C_1\times\cdots\times C_s)\cap\ker L=\{0\}.
\end{equation}
Equivalently, $L|_U$ is injective and
$0\notin\operatorname{conv}\{\overline{L b_1},\ldots,\overline{L b_m}\}$.
We use $\operatorname{conv}\varnothing=\varnothing$.
Thus one rank computation and at most one rational linear feasibility
test suffice.
\end{theorem}

\begin{proof}
The joint weight spaces are finite-dimensional. By
\eqref{cur:finite-monoid-support} we need only test the fibres of
$L$ on $\prod_j\Gamma_j$, since the joint support is a finite
union of translates of this product.

Write a point of $\prod_j C_j$ as $u-\sum_i c_i b_i$ with
$u\in U$ and $c_i\geq0$. If some $c_i>0$, this point is nonzero
by the sum of the parabolic gradings. Dividing by $\sum_i c_i$
then gives the stated convex hull test for membership in the
kernel. If all $c_i$ vanish, only injectivity on $U$ matters.
Failure of either test has a rational witness, since the defining
linear systems are rational. Clearing denominators gives
$0\ne\gamma\in\prod_j\Gamma_j$ with $L\gamma=0$. Its nonnegative
multiples give an infinite fibre.

Conversely, if $m>0$ and both tests hold, strict separation gives
a functional $\ell$ vanishing on $L(U)$ with $\ell(L b_i)\ge1$
for all $i$, after rescaling. In the fibre over $y$ we have
$\sum_i c_i\le-\ell(y)$. Only finitely many nonnegative integer
tuples remain. For each tuple there is at most one $u$ by
injectivity on $U$. This last argument alone suffices for $m=0$.
\end{proof}

\subsection{The fixed Cartan}

For $\hc_0=\hc^\sigma$ the two tests reduce to comparisons of
roots. In the root system of $\g$ form the sets
\[
 R=\bigcup_{j,a}\sigma^a R_{{\rm nil},j}^+,\qquad
 T=\bigcup_{j,a}\sigma^a R_{{\rm cusp},j},
 \qquad 0\leq a<q .
\]
In particular $T=-T$. In the next proposition the factors retain
their labels even when some of their root sets agree.

\begin{proposition}\label{cur:fixed-cartan-test}
The diagonal $\hc^\sigma$-weight spaces of $\bigotimes_j E_j$
are finite-dimensional if and only if the following conditions hold.
\begin{enumerate}
\item $R\cap((-R)\cup T)=\varnothing$.
\item In a common $\sigma$-stable base making all $P_j$ standard,
the map
\[
 (j,\alpha)\longmapsto\langle\sigma\rangle\alpha,
 \qquad \alpha\text{ a cuspidal simple node of factor }j,
\]
is injective.
\end{enumerate}
The first condition guarantees the existence of such a base.
The second can be tested in any one of them. It compares nodes
in the same factor as well as in different factors.
\end{proposition}

\begin{proof}
Roots in one $\sigma$-orbit have the same restriction to $\hc^\sigma$.
A root in $R\cap(-R)$ therefore gives two positive nilradical roots
whose restrictions sum to zero. A root in $R\cap T$ gives a positive
nilradical root and a cuspidal root with equal restrictions.
In either case the corresponding sum of negative nilradical roots,
with a cuspidal root added in the second case, lies in
$\prod_j C_j\cap\ker L$. Its parabolic degree is strictly negative,
even if both roots belong to one factor.

Suppose the first condition holds and let $\Phi$ be the root system
of $\g$. Then
\[
 P_*=\bigcap_{j,a}\sigma^aP_j=\Phi\setminus(-R).
\]
This intersection is closed under root addition and contains at
least one of each pair of opposite roots. Hence it is parabolic
with strict positive roots $R$. Its Levi root system contains $T$.
Average a defining element of the real Cartan over $\sigma$.
The result lies in $\hc^\sigma$, is positive on $R$, and vanishes
on $T$. It therefore gives the required strict separation modulo
$L(U)$ when $R$ is nonempty.

Perturb the averaged element slightly by a regular invariant element
in the original diagram chamber. Such an element exists by averaging
an interior point of that chamber. The perturbed element is regular
and still positive on $R$. Its base is $\sigma$-stable and makes
every $P_j$ standard, since all positive roots belong to $P_*$.
In any such base the cuspidal simple nodes of the labelled factors
give a basis of $U$. Restriction to $\hc^\sigma$ identifies their
images with their orbit averages. Distinct orbits have disjoint
simple-root supports, so these averages are independent exactly
when no orbit occurs twice. The result follows from
Theorem~\ref{cur:tensor-cone-criterion}.
\end{proof}

For example, in type $A_2^{(2)}$ one evaluation point can already
give an infinite multiplicity. The involution of $\mathfrak{sl}_3$
interchanges $\alpha_1$ and $\alpha_2$. Reflect the standard positive
system in $\alpha_1$ to obtain a Borel $B$ with both $-\alpha_1$
and $\alpha_2$ positive. Thus $R\cap(-R)\ne\varnothing$. In the
simple Verma module of highest weight $-2\rho_B$ the vectors
\[
 (e_{\alpha_1}f_{\alpha_2})^k v,\qquad k\geq0,
\]
are nonzero by PBW, where $v$ is a highest vector. Their distinct
weights differ by multiples of $\alpha_1-\alpha_2$, a nonzero
element of $C\cap\ker L$. They all have the same restricted weight.

\subsection{Finite tests for canonicality}
\label{cur:canonical-test}

We first give a matrix test for an arbitrary local datum. For
$\beta\in R_{\rm nil}^+$ let $(e,h,f)$ be the constant triple for
$\beta$. Take $0\ne v\in N_\lambda$ and put $m=\lambda(h)$.

\begin{lemma}\label{cur:sl2-canonical-test}
The operator $f$ is injective on $E$ if and only if either
$m\notin\Z_{\geq0}$ or $m\in\Z_{\geq0}$ and $f^{m+1}v\ne0$
in $E$. The answer is independent of the nonzero vector in
$N_\lambda$.
\end{lemma}

\begin{proof}
Since $ef^kv=k(m-k+1)f^{k-1}v$, the first power of $f$ killing
$v$, if any, has exponent $m+1$. The root dichotomy now gives
both assertions.
\end{proof}

For $m\in\Z_{\geq0}$ choose an integral parabolic grading $\psi$.
Let $(u_i)$ be a weight basis of the homogeneous part of degree
$(m+1)\psi(\beta)$ of $U(\mathfrak n^+\otimes A)$. Put
$\gamma_i=\operatorname{wt}u_i$ and let $\operatorname{pr}_N$
project $\mathcal M(N)$ onto its top. Form the map
\begin{equation}\label{cur:shapovalov-map}
 \begin{aligned}
 Q_{\beta,\lambda}\colon N_\lambda&\longrightarrow
     \bigoplus_i N_{\lambda-(m+1)\beta+\gamma_i},\\
 w&\longmapsto
     \bigl(\operatorname{pr}_N(u_i f^{m+1}\otimes w)\bigr)_i .
 \end{aligned}
\end{equation}
Its matrix is finite and uses only PBW commutations and the
given Levi action.

\begin{proposition}\label{cur:finite-canonicality}
For $m\in\Z_{\geq0}$ and $0\ne v\in N_\lambda$,
\[
 f^{m+1}v\ne0\text{ in }E
 \quad\Longleftrightarrow\quad Q_{\beta,\lambda}(v)\ne0
 \quad\Longleftrightarrow\quad
 Q_{\beta,\lambda}\text{ has full column rank}.
\]
Otherwise $Q_{\beta,\lambda}=0$. Thus one integrality test and
at most one finite rank test per positive nilradical root decide
canonicality.
\end{proposition}

\begin{proof}
A homogeneous $z\in\mathcal M(N)$ lies in the maximal proper
submodule if and only if its cyclic submodule misses the top.
Ordering the PBW factors with the negative factors on the left
gives
\begin{equation}\label{cur:radical-detection}
 z\in Z(N)\quad\Longleftrightarrow\quad
 \operatorname{pr}_N\bigl(U(\mathfrak n^+\otimes A)z\bigr)=0 .
\end{equation}
Indeed negative factors miss the top and Levi factors preserve
degree. For $z=f^{m+1}\otimes v$ only the chosen degree can
contribute. This gives the first equivalence. The second follows
from Lemma~\ref{cur:sl2-canonical-test} applied to all nonzero
vectors of $N_\lambda$.
\end{proof}

\subsection{All negative real roots from the omitted nodes}

The next two propositions apply both to the local current head
\eqref{fcm:local-head} and to the simple head $E$ of a standard
affine parabolic induction. In the current case all root operators
below are constant unless an explicit mode is indicated. Choose
an adapted base $\Pi$, let $I\subseteq\Pi$ be the nodes of the
finite-type Levi, and put $J=\Pi\setminus I$. The simple inducing
module $N$ has finite-dimensional weight spaces and the factors
for the simple summands of the derived Levi are finite-dimensional
or cuspidal.
Write $\alpha_j$ for the simple root at node $j$.

\begin{proposition}\label{cur:omitted-simple-tests}
Put $B=\{j\in J:f_j\text{ is injective on }E\}$. For every
positive real root $\beta$ of the nilradical,
\[
 f_\beta\text{ is injective on }E
 \quad\Longleftrightarrow\quad
 \operatorname{supp}_\Pi\beta\cap B\ne\varnothing .
\]
Thus canonicality amounts to $B=J$. In the current case apply
Proposition~\ref{cur:finite-canonicality} just at the omitted nodes.
Whenever defined, \eqref{cur:shapovalov-map} has rank
$\dim N_\lambda$ if the support meets $B$ and zero otherwise.
\end{proposition}

\begin{proof}
Positive nilradical operators raise degree, and Levi operators
retain the types they have on the top. Thus each node of
$I'=\Pi\setminus B$ is integrable or doubly injective.
As in Proposition~\ref{prop:compatible-parabolic}, its reflection
preserves the injective roots, and adjacent nodes of $I'$ have
the same type. Indeed a reflection at a doubly injective node
adds a multiple of a root available with both signs.

If $\operatorname{supp}_\Pi\beta$ misses $B$, it lies in a single
component of $I'$ containing a node of $J\setminus B$. This node
is integrable, so every node in the component is integrable.
Weyl conjugacy of real roots to simple roots in that subsystem
gives local nilpotence of $f_\beta$.

Otherwise $B\ne\varnothing$ and $I'$ is of finite type.
By \eqref{eq:parabolic-root-cone} applied with Levi $I'$,
$-\beta$ is in the rational cone generated by the
$-w\alpha_j$ with $w\in W_{I'}$ and $j\in B$. Each generator
is injective by reflection invariance. Now
\eqref{eq:injective-cone} gives injectivity of $f_\beta$.
The rank assertion follows from Proposition~\ref{cur:finite-canonicality}.
\end{proof}

For an ordinary finite-dimensional simple Lie algebra, the
integrable root system of a simple module induced from a cuspidal
top is described in \cite[Proposition~1.3(ii)]{M}. See also
\cite[Proposition~7.3 and its proof]{KR} for the criterion in
terms of orthogonality and simple-coroot values. We give the
node test for standard affine parabolics and for truncated current
algebras, where the higher central character also enters.

\begin{proposition}[The omitted nodes]\label{cur:standard-graph-test}
Choose in $N$ a tensor $v$ of highest vectors in the finite-dimensional
factors and nonzero weight vectors in the cuspidal factors. Put
$\lambda=\operatorname{wt}v$. In the current case let
$\operatorname{pr}_{\mathfrak z}$ denote projection of $\mathfrak l$
onto its centre along $[\mathfrak l,\mathfrak l]$.

For $j\in J$, the operator $f_j$ is injective on $E$ if and only
if at least one of the following holds.
\begin{enumerate}
\item The node $j$ is adjacent to a cuspidal Levi node.
\item $\lambda(h_j)\notin\Z_{\geq0}$.
\item In the local current case,
$\chi(\operatorname{pr}_{\mathfrak z}(h_j)\otimes u^s)\ne0$
for some $1\leq s<d$.
\end{enumerate}
In particular, for a standard affine parabolic only the first two
conditions enter the test.
\end{proposition}

\begin{proof}
If $f_j$ is locally nilpotent, $j$ is integrable in the subsystem
on $I'$ of the preceding proof. Hence it cannot be adjacent to a
cuspidal node.

Suppose now that there is no such neighbour. Use $A=\C$ in the
affine case. Take the parabolic whose Levi nodes are $j$ and all
the cuspidal nodes. Its positive nilradical kills $v$. Indeed, each
of its positive roots is either in the original positive nilradical
or positive in a finite-dimensional Levi factor. In the current
case the latter factors act by evaluation. Since $v$ generates $E$,
PBW identifies the new invariant top with the module generated by
$v$ over the new Levi. This top is simple by the argument of
Theorem~\ref{thm:parabolic-reduction-corrected}. The node $j$ is
isolated in this Levi. Consequently
\[
 S=U(\mathfrak{sl}_{2,j}\otimes A)v
\]
is simple. A proper submodule of $S$ misses its highest
$h_j$-weight space $\C v$. The remaining Levi summands commute
with $\mathfrak{sl}_{2,j}\otimes A$ and preserve $h_j$-weights.
By PBW the Levi submodule generated by such a submodule still
misses $\C v$ and must therefore be zero.

In the current case the eigenvalue of $h_j\otimes u^s$ on $v$
for $s>0$ is exactly
$\chi(\operatorname{pr}_{\mathfrak z}(h_j)\otimes u^s)$, since
the derived Levi acts on the original top by evaluation. We use
the rank-one reduction in the proof of Proposition~A.1 of
the arXiv version of~\cite{WilsonTakiff}.
If the last nonzero such eigenvalue occurs at $s$, the Verma module over
$\mathfrak{sl}_{2,j}\otimes A_{s+1}$ with this highest character
is simple by Lemma~\ref{lem:B-takiff-sl2}. Its inflation is $S$
by uniqueness of the simple highest weight quotient. Thus $f_j$
is injective by PBW. If there is no higher eigenvalue, $S$ is
the ordinary simple highest weight module of weight $\lambda(h_j)$,
inflated by evaluation in the current case. Here $f_j$ is injective
exactly when $\lambda(h_j)\notin\Z_{\geq0}$. The root dichotomy
transfers the answer from $S$ to $E$.
\end{proof}

\section{Bounded modules and the cuspidal case}\label{sec:cuspidal-loops}

Suppose we require a common bound for all the rows.
The local parameters simplify in two ways. Multiple points
disappear and a dimension count limits the number of
infinite-dimensional factors.

\subsection{Evaluation at simple points}
\begin{proposition}\label{prop:B-pure-exponential}
If $M(T)$ is bounded, its highest character is purely
exponential. More precisely, unless it is one-dimensional,
there are nonzero numbers $a_1,\ldots,a_s$ in distinct
$\zeta$-orbits and simple highest-weight $\mathfrak g$-modules
$V_1,\ldots,V_s$ such that
\begin{equation}
 E=V_1\otimes\cdots\otimes V_s,\qquad
 (x\otimes t^n)|_E=\sum_{j=1}^{s}a_j^n x^{(j)}
 \quad(x\in\mathfrak g_{\bar n}),
 \label{eq:B-evaluation}
\end{equation}
and $M(T)\simeq W_0(E,u;b)$ with $b$ the original degree of $v_0$.
In particular, for $h\in\mathfrak h_{\bar n}$,
\begin{equation}
 \phi(h\otimes t^n)=\sum_{j=1}^{s}a_j^n\lambda_j(h),
 \label{eq:B-exponential}
\end{equation}
where $\lambda_j$ is the highest weight of $V_j$.
\end{proposition}

\begin{proof}
For nontrivial loop action Lemmas~\ref{lem:B-recurrence}
and~\ref{lem:B-loop-realization} give a bounded coefficient.
For any such coefficient the joint weight spaces in \eqref{fcm:crt}
refine the fixed ones. Fixing weights in all but one factor
bounds that factor, so Lemma~\ref{fcm:bounded-kills-jets} reduces
\eqref{fcm:crt} to evaluation. Restrict to the highest line.
\end{proof}

\begin{lemma}\label{lem:B-highest-root}
Let $V$ be an infinite-dimensional simple highest-weight
$\mathfrak g$-module. Then the negative highest-root operator
$f_\theta$ is injective. Moreover, there are
$\operatorname{rank}\mathfrak g$ linearly independent positive
roots whose negative root operators are injective on $V$.
\end{lemma}

\begin{proof}
In any infinite-dimensional simple weight module for $\g$ the injective
roots span since the set is nonempty by PBW and its span is invariant
under the irreducible Weyl action. Indeed each root outside the span acts integrably
in both signs, so its reflection preserves the set.

For a highest module all injective roots are negative. If
$-\theta$ acted locally nilpotently, reflection in $\theta$
would preserve them. As $\theta$ is dominant, this forces
them all orthogonal to $\theta$, contradicting spanning.
\end{proof}

\begin{lemma}\label{lem:B-small-torus}
Let $\mathfrak h'\subset\mathfrak h$ be the Lie algebra of a
proper algebraic subtorus. An infinite-dimensional simple
highest-weight $\mathfrak g$-module cannot have uniformly
bounded $\mathfrak h'$-weight spaces. In particular this
applies to $\mathfrak h'=\mathfrak h^\sigma$ when $\sigma\ne1$.
\end{lemma}

\begin{proof}
In a tensor product of simple weight modules take a basis of
injective roots in each infinite-dimensional factor as above.
On any subtorus with bounded multiplicities the indexed list of
restricted roots remains linearly independent. Otherwise rationality gives a nonzero integral relation
$a=a^+-a^-$. Applying the root operators in fixed order with exponents
$ka^++(n-k)a^-$, $0\le k\le n$, to a nonzero joint weight vector
gives $n+1$ distinct joint weights over one restricted weight.
For $V$ alone this excludes every proper subtorus, including
the fixed torus when $\sigma\ne1$.
\end{proof}

\begin{proposition}[Bounded loop components]\label{prop:B-corrected-441}
Let $E$ be a nontrivial simple coefficient as in
Proposition~\ref{fcm:coefficient-data}, with finite-dimensional
$\hc_0$-weight spaces. A simple component of $\mathscr L(E;b)$
is bounded if and only if all the minimal local orders are one
and the following condition holds.
\begin{enumerate}
\item In the untwisted case at most one factor is infinite-dimensional,
and that factor, if present, has bounded $\hc$-weight multiplicities.
\item In the twisted case all factors are finite-dimensional.
\end{enumerate}
In either case every component is then bounded.
\end{proposition}

\begin{proof}
By Theorem~\ref{fc:components} the components are degree
translates and in each degree their direct sum is a copy of $E$.
Thus a bound for one component is equivalent to a bound for $E$
on $\hc_0$. As in the proof of
Proposition~\ref{prop:B-pure-exponential}, all factors are then
bounded evaluation modules. If $p$ factors are infinite-dimensional,
the independence argument of Lemma~\ref{lem:B-small-torus} gives
\[
 p\operatorname{rank}\g \le \dim\hc_0 .
\]
Conversely each finite factor multiplies a bound by at most its
dimension. Compare \cite[Theorems~4.5 and~4.6]{BLL}.
\end{proof}

\begin{example}\label{ex:unbounded-factor}
In the untwisted case the converse in
\cite[Proposition~4.41(ii)]{DG} requires boundedness of the one
allowed infinite-dimensional factor.
Let $\g=\mathfrak{sl}_3$, with simple roots $\alpha_1,\alpha_2$,
and take the Verma module of highest weight $-2\rho$.
It is simple since each pairing
$\langle-2\rho+\rho,\beta^\vee\rangle$ for a positive root
$\beta$ is a negative integer, so none satisfies the Verma
reducibility criterion. At weight
$-2\rho-n(\alpha_1+\alpha_2)$ its dimension is $n+1$, by
the PBW monomials with exponents
$(n-j,j,n-j)$ on the three negative root directions,
$0\le j\le n$. Its one-point evaluation loop module has the
same unbounded full weight multiplicities. Thus ``at most one
infinite-dimensional factor'' alone is not sufficient.
\end{example}

\begin{theorem}\label{thm:bounded-type-restriction}
If an affine Lie algebra has a simple bounded nonintegrable
weight module, it is of untwisted type $A_\ell^{(1)}$ or
$C_\ell^{(1)}$.
\end{theorem}

\begin{proof}
Apply Theorem~\ref{gen:delooping} and
Proposition~\ref{prop:B-corrected-441}. Since finite horizontal
support implies integrability, there must be an infinite-dimensional
bounded factor. Thus the algebra is untwisted
and the type follows from \cite[Proposition~4.8 and Lemma~5.3(ii)]{M}.
\end{proof}

\subsection{The cuspidal loop}
Take the untwisted loop algebra and distinct $a_0,\ldots,a_k\in\C^*$.
Let $N$ be a simple cuspidal $\g$-module with finite-dimensional
weight spaces and let $F_1,\ldots,F_k$ be nontrivial simple
finite-dimensional $\g$-modules, allowing $k=0$. Put
\[
 L=\mathscr L_{\mathbf a}(N,F_1,\ldots,F_k;b),\qquad
 E=N\otimes F_1\otimes\cdots\otimes F_k .
\]
Proposition~\ref{fcm:coefficient-data} gives simplicity of $E$
and recovers its factors. The unique infinite factor forces
trivial stabilizer.

\begin{theorem}\label{thm:cuspidal-loop-simple}
The module $L$ is simple and cuspidal. If the common weight
multiplicity of $N$ is $d$, the common full weight multiplicity of
$L$ is $d\prod_{i=1}^k\dim F_i$.
\end{theorem}

\begin{proof}
Theorem~\ref{fc:components} gives simplicity. More generally,
for any first factor, the root action before the degree shift
is $A+B$ with $A=a_0^n x_\alpha^{(0)}$ and $B$ commuting nilpotent.
It is injective exactly when $A$ is, since either nonzero kernel meets
$\ker B$ by $B$-stability. Here each finite-factor weight
contributes $d$ times its multiplicity since $N$ fills its coset
by Lemma~\ref{lem:all-injective-finite-length}.
\end{proof}

\subsection{Isomorphism parameters}

\begin{theorem}\label{thm:cuspidal-loop-isomorphism}
Two such loops, with primed and unprimed data, are isomorphic
exactly when $b-b'\in\Z$, $k=k'$ and, after permuting the finite
factors, for some $c\in\C^*$ we have
\[
 N\simeq N',\qquad F_i\simeq F'_i\ (1\le i\le k),\qquad
 a'_i=ca_i\ (0\le i\le k).
\]
Up to arbitrary shifts of $D$, omit the condition on $b-b'$.
\end{theorem}

\begin{proof}
In Theorem~\ref{fc:isomorphism} the stabilizers are trivial,
and by \eqref{fcm:crt} a rotation simply transports each labelled
factor from $a_i$ to $ca_i$, proving both directions.
\end{proof}

\begin{remark}
A trivial factor would make its evaluation point undetectable.
Simplicity here uses $D$. For example,
$E\otimes(z-c)^j\C[z,z^{-1}]$ is a proper loop submodule for
$c\ne0$ and $j\ge1$.
\end{remark}

\subsection{Reversing the localizations}
A description of the individual twists can be useful even when
one knows the coefficient directly. Here we allow denominators
of arbitrary degree.
\begin{lemma}
\label{loc:reverse-chain}
Let $\mathcal G=\mathcal A(\mathfrak g)$ be untwisted, and suppose that
simple bounded modules $T_0,\ldots,T_s$ satisfy
\[
 T_{j-1}\cong D_{F_j}^{x_j}T_j,
 \qquad F_j=f_{\alpha_j}\otimes t^{r_j},\qquad 1\le j\le s,
\]
where each $F_j$ is injective on $T_j$. Suppose also that, for a
simple highest-weight $\mathfrak g$-module $E$ and finite-dimensional
simple modules $V_1,\ldots,V_k$, one has
\begin{equation}
 \mathscr L_{\mathbf a}(E,V_1,\ldots,V_k;b_s)
   \cong\bigoplus_{i=1}^{h}T_s[c_i].
 \label{loc:end-loop}
\end{equation}
Then there are weight $\mathfrak g$-modules $W_j$ and scalars $b_j$,
with $W_s=E$,
\[
 W_{j-1}=D_{f_{\alpha_j}}^{x_j}W_j,
 \qquad b_{j-1}=b_j-r_jx_j,
\]
such that
\begin{equation}
 \mathscr L_{\mathbf a}(W_j,V_1,\ldots,V_k;b_j)
   \cong\bigoplus_{i=1}^{h}T_j[c_i]
 \qquad(0\le j\le s).
 \label{loc:all-loops}
\end{equation}
In particular, all the finite-dimensional Lie algebra localizations
in this formula are taken at injective operators.
\end{lemma}

\begin{proof}
Descend from \eqref{loc:end-loop}. The injectivity criterion in
the proof of Theorem~\ref{thm:cuspidal-loop-simple} permits
Proposition~\ref{loc:loop} at each step, since localization commutes
with direct sums and shifts of $D$.
\end{proof}

\begin{corollary}
\label{loc:cuspidal-reverse}
In Lemma~\ref{loc:reverse-chain}, suppose that $T_0$ is cuspidal.
Assume the evaluation parameters are distinct and the finite factors
are nontrivial. Then $T_0$, up to a shift of $D$, is isomorphic to
$\mathscr L_{\mathbf a}(N,V_1,\ldots,V_k;b)$ for a simple cuspidal
$\mathfrak g$-module $N$.
\end{corollary}

\begin{proof}
$E$ must be infinite-dimensional by the last denominator, or
cuspidality when $s=0$. Thus the stabilizer is trivial and
$h=1$ by Theorem~\ref{fc:components}. In \eqref{loc:all-loops}
the final loop is simple, so $W_0$ is simple by faithful exactness of the
loop construction, has finite weight spaces by fixing the other
factors and degree, and is cuspidal by the same injectivity criterion.
\end{proof}

\subsection{The cuspidal parameters}
The next statement includes the classification up to shift of
\cite[Theorem~4.42]{DG} and retains the degree eigenvalue.
\begin{theorem}\label{thm:cuspidal-classification}
A simple cuspidal affine module in $\Wfin$ has level zero and
constant weight multiplicity on its support. Such modules occur
precisely in untwisted types $A_\ell^{(1)}$ and $C_\ell^{(1)}$.
All are of the form $\mathscr L_{\mathbf a}(N,F_1,\ldots,F_k;b)$
of Theorem~\ref{thm:cuspidal-loop-simple}, with isomorphism given by
Theorem~\ref{thm:cuspidal-loop-isomorphism}.
\end{theorem}

\begin{proof}
Corollary~\ref{lem:cuspidal-bound} gives constant multiplicity.
Apply Theorem~\ref{thm:bounded-type-restriction} and its proof.
The unique infinite-dimensional factor is cuspidal by the
injectivity criterion in the proof of
Theorem~\ref{thm:cuspidal-loop-simple}. Indeed all components
are translates of the given module. Conversely that theorem
gives cuspidality, and Mathieu~\cite{M} supplies examples in
both series with $k=0$.
\end{proof}

\begin{remark}[Parameter normalization]
Normalize $a_0=1$ by simultaneous rescaling. This leaves a
labelled set of finite factors and $b\bmod\Z$. Neither a diagram
automorphism nor inversion of the loop variable is part of
the equivalence.
\end{remark}

\section{The classification with the derivation fixed}
\label{sec:full-classification}

For nonintegrable modules Theorem~\ref{main:growth} distinguishes
two constructions. In the growth case we specify a parabolic and
its highest space. In the periodic case we specify a coefficient
module and a residue class.

\subsection{Standard parabolic data}

For a proper standard $P$ of either orientation, use the
Levi data of Section~\ref{sec:finite-current-coefficients}
at $d=1$. Thus a central character $\xi$ and labelled simple
factors $N_i$ (finite-dimensional of dominant integral highest
weight or cuspidal of type $A,C$) give
\[
 \mathcal L=\mathfrak z_{\mathcal L}\oplus\bigoplus_i\mathfrak l_i,
 \qquad S=\C_\xi\otimes\bigotimes_i N_i,\qquad
 M(P,S)=V_{\mathcal P}(S).
\]
In an adapted base $\Pi$ with Levi nodes $I$ take the weight
$\lambda$ of Proposition~\ref{cur:standard-graph-test}, highest
in the finite factors and arbitrary in the cuspidal ones. Require
\begin{equation}\label{full:standard-graph}
 \lambda(h_j)\notin\mathbb Z_{\ge0}
 \qquad
 \text{for each \(j\in\Pi\setminus I\) adjacent to no cuspidal Levi node.}
\end{equation}
At these nodes $h_j$ kills the cuspidal root lattice.
By Propositions~\ref{cur:standard-graph-test}
and~\ref{cur:omitted-simple-tests} this single weight therefore
tests all negative real nilradical operators for injectivity.

\subsection{Finite-current loop data}

Fix a primitive root $\epsilon_r$ for each stabilizer order $r$.
\begin{enumerate}
\item Take a nonempty finite set of nonzero points $a_j$ modulo
$\zeta$, with one nontrivial local head $E_j$ per orbit in the
coordinates of \eqref{fcm:crt}.
\item Use the canonical parameters of
Theorem~\ref{fcm:local-classification} with the node test of
Proposition~\ref{cur:standard-graph-test} and the minimal orders
$d_j$ of Remark~\ref{fcm:minimal-jets}.
\item Apply Proposition~\ref{cur:fixed-cartan-test} to impose
\begin{equation}\label{full:cone-condition}
 \left(\prod_j C_j\right)\cap
 \ker\left((x_j)_j\longmapsto
                  \sum_jx_j|_{\mathfrak h^\sigma}\right)
       =\{0\}.
\end{equation}
This gives exactly the coefficients $E=\bigotimes_j E_j$
with finite fixed-Cartan weight spaces.
\end{enumerate}

Identify coefficients up to simultaneous rotation. The following
calculation gives both the orbit $O$ and the number $r_O$ needed
to specify the degree parameter.
Expand each point orbit, labelling $a$ by the transported local
module $T$ in the coordinate $t/a-1$. For each isomorphism class
of labels form the polynomial
\[
 p_T(s)=\prod_{a:\,\mathrm{label}(a)=T}(1-s/a).
\]

\begin{proposition}\label{full:gcd}
Two coefficients lie in the same orbit if and only if their
families of polynomials agree after a common substitution
$s\mapsto s/c$, $c\ne0$. For any representative $E_O$ we have
\[
 \Gamma(E_O)=\mu_{r_O},\qquad
 r_O=\gcd\{n>0:[s^n]p_T(s)\ne0\text{ for some }T\}.
\]
In particular $r_O$ divides each label count. If a local Levi
has a cuspidal factor then $r_O\mid q$.
\end{proposition}
\begin{proof}
Proposition~\ref{fcm:coefficient-data} recovers the labelled
point orbits, and rotation by $c$ multiplies every point by $c$.
The stabilizer thus consists of the $c$ with $c^n=1$ for every
indicated exponent. The highest exponent for a label is its count.
Finally, a stabilizing rotation moving a point with a cuspidal
direction to another point orbit would repeat a restricted
cuspidal direction, contrary to Proposition~\ref{cur:fixed-cartan-test}.
Thus every stabilizing rotation preserves this point orbit
setwise and belongs to $\mu_q$.
\end{proof}

For instance, the two equal labels at $a$ and $-a$ in
Section~\ref{sec:finite-current-loops} give $p_T(s)=1-s^2/a^2$
and $r_O=2$. With two distinct labels in the untwisted case the
two linear polynomials instead give $r_O=1$. Thus the unlabelled
set of points alone does not determine the period.

For each $O$ fix $E_O$ and an implementer $u_O$ of $\epsilon_{r_O}$
as in \eqref{fc:u-normalization}. This specifies the reference
component $W_0(E_O,u_O;0)$.

\subsection{Isomorphism classes}

\begin{theorem}[Classification]\label{thm:full-classification}
The simple affine weight modules in $\Wfin$ are parametrized,
up to isomorphism intertwining $D$, by the following disjoint list.
\begin{enumerate}
\item A scalar $b$, giving the one-dimensional module $\C_b$
with zero derived action and $D=b$.
\item For a fixed affine base, a dominant integral highest weight
or an antidominant integral lowest weight of nonzero level,
including its value on $D$. These give the integrable modules of
nonzero level.
\item An actual proper standard parabolic root set $P$ of either
orientation and the isomorphism class of its labelled Levi data
$(\xi,\{N_i\})$ satisfying \eqref{full:standard-graph}. The module
is $M(P,S)$.
\item The simple loop components, parametrized by
\begin{equation}\label{full:orbit-labels}
 \bigsqcup_O \mathbb C/(r_O\mathbb Z),
 \qquad [s]\longmapsto W_0(E_O,u_O;s),
\end{equation}
where \(O\) ranges over the common rotation orbits of the admissible
local data satisfying \eqref{full:cone-condition}. The central
element acts by zero. In the chosen model over \(O\), the component
\(W_j(E_O,u_O;b)\) has parameter \([b-j]\).
Theorem~\ref{fc:isomorphism} compares different choices of
representatives and implementers.
\end{enumerate}
\end{theorem}

\begin{proof}
Trivial derived action gives (1). A period bounds each row, so
Theorem~\ref{gen:delooping} and Propositions~\ref{fcm:coefficient-data}
and~\ref{cur:fixed-cartan-test} give (4). Conversely
\eqref{full:cone-condition} gives finite full weight spaces, and
Theorem~\ref{fc:components} gives a period on each component.

By Theorems~\ref{glob:parabolic-dichotomy} and~\ref{gen:delooping}
all real-root families of a nonperiodic nonintegrable module are
mixed. Each simple Levi summand has just one root type by
Proposition~\ref{prop:compatible-parabolic}.
Lemma~\ref{fcm:tensor-factorization} thus gives finite-dimensional
or cuspidal factors, as in Theorem~\ref{fcm:local-classification}
at $d=1$. The real root operators in the opposite
nilradical are injective, so Proposition~\ref{cur:standard-graph-test}
gives \eqref{full:standard-graph}.
Conversely Proposition~\ref{glob:standard-induction-finite} gives
finite weight spaces. Propositions~\ref{cur:standard-graph-test}
and~\ref{cur:omitted-simple-tests} show that
\eqref{full:standard-graph} recovers exactly the prescribed
canonical parabolic. Since the parabolic degree of $\delta$ is nonzero, the two tails
of each real-root family lie in opposite nilradicals. Thus these
modules are nonintegrable and cannot be periodic, by
Lemma~\ref{glob:line-bound-consequences}.

It remains to recover the nonzero-level integrable classification
\cite{Chari,CP}, since Corollary~\ref{gen:integrable-level-zero}
puts nontrivial level-zero integrable modules in (4).
Fix a degree-zero root $\alpha$. On all weights $\mu$ we have
$\mu(h_{\alpha+nq\delta})=\mu(h_\alpha)+nc$ by the loop bracket,
with $c$ a nonzero integer by the level and integrability.
Reverse the positive system, $\delta$ and $D$ if necessary so $c>0$.
For $n$ sufficiently large, integrability of the root triple gives
an injection $f_{\alpha+nq\delta}:M_{\mu+nq\delta}\to M_{\mu-\alpha}$
by positivity of the source coroot value. Replacing $\mu$ by
$\mu+s\delta$, $0\le s<q$, bounds every upper half-line. Its
support terminates by Proposition~\ref{prop:bounded-level-zero}.
In each nonzero degree layer the least-norm argument in
Lemma~\ref{bnd:integrable-levi} gives a horizontal weight $\nu$
with $|\nu(h_\beta)|\le1$ for every horizontal root $\beta$ of
$\g^\sigma$. This uses only the degree-zero triples. There are
only finitely many such integral weights, so the degrees, which
lie in one integral coset, have a maximum. A horizontal highest
vector in that finite-dimensional layer gives (2), using Weyl conjugacy
for any other standard base of this orientation. Conversely the usual
simple highest quotient for dominant integral data is integrable by
the simple-root string relations and has finite weight spaces by PBW.

The sign of $c$ in the original orientation distinguishes the
two cases of (2). In (1)--(3) the character, extremal weight
and canonical top, respectively, determine the simple head and
are recovered from it (Theorem~\ref{thm:parabolic-reduction-corrected}
for (3)). In (4) the simple loop quotients recover $O$ by
Theorem~\ref{fc:restriction} and Proposition~\ref{fc:period-quotient}.
Transport to $E_O$ and adjust $j$ for the scalar relating the
implementers as in Theorem~\ref{fc:isomorphism}. For an integer
lift of $j$ we have
\[
 W_j(E_O,u_O;b)\longrightarrow W_0(E_O,u_O;b-j),\qquad
 v\otimes z^m\longmapsto v\otimes z^{m+j}.
\]
This preserves $D$ since $(b-j)+(m+j)=b+m$. Two shifts of the
reference component are isomorphic exactly when their difference
is a period degree, hence lies in $r_O\Z$, independently of the lift.
\end{proof}

In Chari's category $\widetilde{\mathcal O}$ the corresponding
shift appears in \cite[(7.4) and Proposition~7.4]{CHZ}. Their
degree-$m$ coefficient has index $i-m$. With the inverse
implementer this is our index $m+j$ for $j=-i$, so their
$b+i$ agrees with $b-j$.

\subsection{Change of ground field}

\begin{corollary}\label{full:arbitrary-field}
Theorem~\ref{thm:full-classification}, including the parameter
tests and isomorphism relations, holds with $\C$ replaced by any
algebraically closed field $\Bbbk$ of characteristic zero. Choose
the primitive roots of unity in $\Bbbk$.
\end{corollary}

\begin{proof}
The Weyl groups and cones use the real spans of the abstract
root lattices. In the integrable case we compare only integral
coroot values. The Heisenberg calculation, interpolation and
traces work over $\Bbbk$. A finite weight space suffices to detect
scalar endomorphisms as in Theorem~\ref{fc:restriction}.
The results of \cite{M,BLL} used here allow this field.
\end{proof}

\section*{Declaration of generative AI use}

We thank ChatGPT for help in exploring proof strategies and checking
calculations. We take responsibility for verifying and presenting the arguments.


\begin{thebibliography}{99}
\raggedright

\bibitem{BGLZ}
P. Batra, X. Guo, R. Lu and K. Zhao,
\emph{Highest weight modules over pre-exp-polynomial Lie algebras},
Journal of Algebra \textbf{322} (2009), 4163--4180.
\href{https://doi.org/10.1016/j.jalgebra.2009.09.024}{doi:10.1016/j.jalgebra.2009.09.024}.

\bibitem{BL}
D. J. Britten and F. W. Lemire,
\emph{On level $0$ affine Lie modules},
Canadian Mathematical Bulletin \textbf{37} (1994), no. 3, 310--314.
\href{https://doi.org/10.4153/CMB-1994-047-9}{doi:10.4153/CMB-1994-047-9}.

\bibitem{BLL}
D. Britten, M. Lau and F. Lemire,
\emph{Weight modules for current algebras},
Journal of Algebra \textbf{440} (2015), 245--263.
\href{https://doi.org/10.1016/j.jalgebra.2015.05.025}{doi:10.1016/j.jalgebra.2015.05.025}.

\bibitem{CG}
V. Chari and J. Greenstein,
\emph{Graded level zero integrable representations of affine Lie algebras},
Transactions of the American Mathematical Society \textbf{360}
(2008), 2923--2940.
\href{https://doi.org/10.1090/S0002-9947-07-04394-2}{doi:10.1090/S0002-9947-07-04394-2}.

\bibitem{Chari}
V. Chari,
\emph{Integrable representations of affine Lie-algebras},
Inventiones Mathematicae \textbf{85} (1986), 317--335.
\href{https://doi.org/10.1007/BF01389093}{doi:10.1007/BF01389093}.

\bibitem{CP}
V. Chari and A. Pressley,
\emph{Integrable representations of twisted affine Lie algebras},
Journal of Algebra \textbf{113} (1988), 438--464.
\href{https://doi.org/10.1016/0021-8693(88)90171-8}{doi:10.1016/0021-8693(88)90171-8}.

\bibitem{CGT}
F. Chen, Y. Gao and S. Tan,
\emph{Realizations of $A_1^{(1)}$-modules in category $\widetilde{\mathcal O}$},
Representation Theory \textbf{27} (2023), 149--176.
\href{https://doi.org/10.1090/ert/632}{doi:10.1090/ert/632}.

\bibitem{CHZ}
F. Chen, X. Huang and R. Zhou,
\emph{Parabolic induction for Takiff algebras and character formulas
in Chari's category $\widetilde{\mathcal O}$}, preprint, 2026.
\href{https://arxiv.org/abs/2610.02787}{arXiv:2610.02787}.

\bibitem{DFG}
I. Dimitrov, V. Futorny and D. Grantcharov,
\emph{Parabolic sets of roots},
in \emph{Groups, Rings and Group Rings},
Contemporary Mathematics \textbf{499} (2009), 61--73.
\href{https://doi.org/10.1090/conm/499/09791}{doi:10.1090/conm/499/09791}.

\bibitem{DG}
I. Dimitrov and D. Grantcharov,
\emph{Classification of simple weight modules over affine Lie algebras},
preprint, 2009.
\href{https://arxiv.org/abs/0910.0688v1}{arXiv:0910.0688v1}.

\bibitem{EK}
A. Elduque and M. Kochetov,
\emph{Graded simple modules and loop modules},
Contemporary Mathematics \textbf{688} (2017), 53--85.
\href{https://doi.org/10.1090/conm/688/13826}{doi:10.1090/conm/688/13826}.

\bibitem{FGM}
V. Futorny, D. Grantcharov and R. A. Martins,
\emph{Localization of free field realizations of affine Lie algebras},
Letters in Mathematical Physics \textbf{105} (2015), 483--502.
\href{https://doi.org/10.1007/s11005-015-0752-3}{doi:10.1007/s11005-015-0752-3}.

\bibitem{FT}
V. Futorny and A. Tsylke,
\emph{Classification of irreducible nonzero level modules with
finite-dimensional weight spaces for affine Lie algebras},
Journal of Algebra \textbf{238} (2001), no. 2, 426--441.
\href{https://doi.org/10.1006/jabr.2000.8648}{doi:10.1006/jabr.2000.8648}.

\bibitem{Kac}
V. G. Kac, \emph{Infinite-Dimensional Lie Algebras},
third edition, Cambridge University Press, 1990.

\bibitem{KR}
K. Kawasetsu and D. Ridout,
\emph{Relaxed highest-weight modules II: Classifications for affine vertex algebras},
Communications in Contemporary Mathematics \textbf{24} (2022), no.~5, 2150037.
\href{https://doi.org/10.1142/S0219199721500371}{doi:10.1142/S0219199721500371}.
\href{https://arxiv.org/abs/1906.02935v3}{arXiv:1906.02935v3}.

\bibitem{Lau}
M. Lau, \emph{Classification of Harish-Chandra modules for current algebras},
Proceedings of the American Mathematical Society \textbf{146}
(2018), 1015--1029.
\href{https://doi.org/10.1090/proc/13834}{doi:10.1090/proc/13834}.
\href{https://arxiv.org/abs/1705.03989v1}{arXiv:1705.03989v1}.

\bibitem{M}
O. Mathieu, \emph{Classification of irreducible weight modules},
Annales de l'Institut Fourier \textbf{50} (2000), no. 2, 537--592.
\href{https://doi.org/10.5802/aif.1765}{doi:10.5802/aif.1765}.

\bibitem{Rao}
S. Eswara Rao,
\emph{Classification of loop modules with finite dimensional weight spaces},
Mathematische Annalen \textbf{305} (1996), 651--663.
\href{https://doi.org/10.1007/BF01444242}{doi:10.1007/BF01444242}.

\bibitem{W}
B. J. Wilson, \emph{A character formula for the category
$\widetilde{\mathcal O}$ of modules for affine $\mathfrak{sl}_2$},
International Mathematics Research Notices \textbf{2008}, rnn092.
\href{https://doi.org/10.1093/imrn/rnn092}{doi:10.1093/imrn/rnn092}.

\bibitem{WilsonTakiff}
B. J. Wilson, \emph{Highest-weight theory for truncated current Lie algebras},
Journal of Algebra \textbf{336} (2011), 1--27.
\href{https://doi.org/10.1016/j.jalgebra.2011.04.015}{doi:10.1016/j.jalgebra.2011.04.015}.
\href{https://arxiv.org/abs/0705.1203v1}{arXiv:0705.1203v1}.

\end{thebibliography}
\end{document}